\documentclass[11pt,a4paper]{amsart}
\usepackage[T1]{fontenc}
\usepackage{lmodern}
\usepackage{amsmath,amssymb,amsthm}
\usepackage[margin=27mm]{geometry}
\usepackage[hidelinks]{hyperref}
\usepackage{microtype}

\usepackage{tikz}
\usetikzlibrary{arrows.meta}
\definecolor{BLblue}{RGB}{30,79,137}
\definecolor{BLorange}{RGB}{184,87,31}
\tikzset{
  bl axis/.style={-{Stealth[length=1.6mm]},black!55,line width=.4pt},
  bl cone/.style={black!40,line width=.5pt},
  bl lower/.style={BLblue,line width=1.35pt,line cap=round,line join=round},
  bl upper/.style={BLorange,line width=1.35pt,line cap=round,line join=round},
  bl curve/.style={BLblue,line width=1.1pt},
  bl dual/.style={BLorange,line width=1.1pt},
  bl support/.style={black!55,dashed,line width=.55pt},
  bl lower ray/.style={BLblue,dashed,line width=.65pt,
                      -{Stealth[length=1.8mm]}},
  bl upper ray/.style={BLorange,dashed,line width=.65pt,
                      -{Stealth[length=1.8mm]}},
  bl upper vertex/.style={rectangle,fill=BLorange,
                         inner sep=0pt,minimum size=3.4pt}
}
\newcommand{\BLLattice}[4]{%
  \foreach \blx in {#1,...,#2}
    \foreach \bly in {#3,...,#4}
      \fill[black!24] (\blx,\bly) circle[radius=.6pt];
}

\newcommand{\SingleSailFigure}{%
\begin{tikzpicture}[scale=.68,font=\small]
  \path[use as bounding box] (-.8,-1.75) rectangle (4.35,6.7);
  \coordinate (A0) at (2,-1);
  \coordinate (A1) at (1,0);
  \coordinate (A2) at (1,2);
  \coordinate (A3) at (2,5);
  \begin{scope}
    \clip (-.55,-1.5) rectangle (4.05,6.3);
    \fill[BLblue!8] (A0)--(A1)--(A2)--(A3)
       --(22,55)--(22,-11)--cycle;
    \BLLattice{0}{4}{-1}{6}
    \draw[bl cone] (0,0)--(4.05,-2.025);
    \draw[bl cone] (0,0)--(2.6,6.5);
    \draw[bl lower ray] (A0)--(3,-1.5);
    \draw[bl lower ray] (A3)--(2.48,6.2);
  \end{scope}
  \draw[bl axis] (-.55,0)--(4.12,0) node[right] {$\xi$};
  \draw[bl axis] (0,-1.5)--(0,6.4) node[above] {$\eta$};
  \draw[bl lower] (A0)--(A1)--(A2)--(A3);
  \foreach \p in {A0,A1,A2,A3}
    \fill[BLblue] (\p) circle[radius=1.9pt];
  \fill[black] (1,1) circle[radius=1.3pt];
  \node[below left] at (0,0) {$O$};
  \node[below right,BLblue] at (A0) {$A_0$};
  \node[below left,BLblue] at (A1) {$A_1$};
  \node[above left,BLblue] at (A2) {$A_2$};
  \node[above left,BLblue] at (A3) {$A_3$};
  \node[anchor=west] at (1.64,-.45) {$a_0=1$};
  \node[anchor=west] at (1.12,1) {$a_2=2$};
  \node[anchor=west] at (1.65,3.4) {$a_4=1$};
  \node[BLblue] at (3.3,5.3) {$K(\gamma)$};
\end{tikzpicture}%
}

\newcommand{\TriangleDualFigure}{%
\begin{tikzpicture}[scale=.95,font=\small]
  \path[use as bounding box] (-2.75,-1.75) rectangle (3.75,2.75);
  \coordinate (A0) at (1,0);
  \coordinate (A1) at (1,2);
  \coordinate (A2) at (-2,-1);
  \coordinate (B0) at (0,1);
  \coordinate (B1) at (-1,-1);
  \coordinate (B2) at (3,1);
  \begin{scope}
    \clip (-2.6,-1.6) rectangle (3.6,2.6);
    \BLLattice{-2}{3}{-1}{2}
    \draw[BLorange!45,line width=.5pt] (-1.5,-2)--(1.3,3.6);   
    \draw[BLorange!45,line width=.5pt] (-3,-2)--(4,1.5);       
    \draw[BLorange!45,line width=.5pt] (-3,1)--(4,1);          
  \end{scope}
  \draw[bl axis] (-2.6,0)--(3.65,0) node[right] {$x$};
  \draw[bl axis] (0,-1.6)--(0,2.65) node[above] {$y$};
  \draw[bl lower] (A0)--(A1)--(A2)--cycle;
  \draw[bl upper] (B0)--(B1)--(B2)--cycle;
  \foreach \p in {A0,A1,A2}
    \fill[BLblue] (\p) circle[radius=1.8pt];
  \foreach \p in {B0,B1,B2}
    \node[bl upper vertex] at (\p) {};
  \fill[black] (0,0) circle[radius=1.1pt];
  \node[below left] at (0,0) {$O$};
  \node[below right,BLblue] at (A0) {$A_0$};
  \node[right,BLblue] at (A1) {$A_1$};
  \node[left,BLblue] at (A2) {$A_2$};
  \node[above left,BLorange] at (B0) {$B_0$};
  \node[below,BLorange] at (B1) {$B_1$};
  \node[below right,BLorange] at (B2) {$B_2$};
\end{tikzpicture}%
}

\newcommand{\SailPairFigure}{%
\begin{tikzpicture}[scale=.86,font=\small]
  \path[use as bounding box] (-1.85,-1.85) rectangle (4.25,6.95);
  \coordinate (A0) at (2,-1);
  \coordinate (A1) at (1,0);
  \coordinate (A2) at (1,2);
  \coordinate (A3) at (2,5);
  \coordinate (B0) at (-1,1);
  \coordinate (B1) at (0,1);
  \coordinate (B2) at (1,3);
  \begin{scope}
    \clip (-1.65,-1.5) rectangle (3.25,6.55);
    \fill[BLblue!6] (A0)--(A1)--(A2)--(A3)
       --(22,55)--(22,-11)--cycle;
    \fill[BLorange!7] (B0)--(B1)--(B2)
       --(21,53)--(-11,11)--cycle;
    \BLLattice{-1}{3}{-1}{6}
    \draw[bl cone] (0,0)--(3.2,-1.6);
    \draw[bl cone] (0,0)--(-1.65,1.65);
    \draw[bl cone] (0,0)--(2.62,6.55);
    \draw[bl lower ray] (A0)--(3,-1.5);
    \draw[bl lower ray] (A3)--(2.58,6.45);
    \draw[bl upper ray] (B0)--(-1.6,1.6);
    \draw[bl upper ray] (B2)--(2.2,6);
  \end{scope}
  \draw[bl axis] (-1.7,0)--(3.45,0) node[right] {$\xi$};
  \draw[bl axis] (0,-1.55)--(0,6.7) node[above] {$\eta$};
  \draw[bl lower] (A0)--(A1)--(A2)--(A3);
  \draw[bl upper] (B0)--(B1)--(B2);
  \foreach \p in {A0,A1,A2,A3}
    \fill[BLblue] (\p) circle[radius=1.7pt];
  \foreach \p in {B0,B1,B2}
    \node[bl upper vertex] at (\p) {};
  \fill[black] (1,1) circle[radius=.85pt];
  \node[below left] at (0,0) {$O$};
  \node[above right,BLblue] at (A0) {$A_0$};
  \node[above left,BLblue] at (A1) {$A_1$};
  \node[right,BLblue] at (A2) {$A_2$};
  \node[right,BLblue] at (A3) {$A_3$};
  \node[below left,BLorange] at (B0) {$B_0$};
  \node[above left,BLorange] at (B1) {$B_1$};
  \node[above left,BLorange] at (B2) {$B_2$};
  \node[BLblue] at (2.65,1.6) {$K_-$};
  \node[BLorange] at (-.8,3.7) {$K_+$};
  \node[anchor=west,black!60] at (2.75,6.45)
       {$\eta=\frac52\xi$};
\end{tikzpicture}%
}

\newcommand{\GoldenFigure}{%
\begin{tikzpicture}[scale=.82,font=\small]
  \path[use as bounding box] (-3.55,-2.6) rectangle (3.95,5.75);
  \begin{scope}
    \clip (-3.3,-2.35) rectangle (3.6,5.4);
    \fill[BLblue!6] (0,0)--(3.337,5.4)--(3.6,5.4)--(3.6,-2.225)--cycle;
    \fill[BLorange!7] (0,0)--(3.337,5.4)--(-3.3,5.4)--(-3.3,2.04)--cycle;
    \BLLattice{-3}{3}{-2}{5}
    \draw[bl cone] (-1.452,-2.35)--(3.337,5.4);
    \draw[bl cone] (-3.3,2.04)--(3.6,-2.225);
    \draw[BLblue,line width=.85pt] (13,-8)--(5,-3)--(2,-1)--(1,0)--(1,1)--(2,3)--(5,8);
    \draw[BLorange,line width=.85pt] (-8,5)--(-3,2)--(-1,1)--(0,1)--(1,2)--(3,5)--(8,13);
    \draw[BLblue!45,line width=1.6pt,opacity=.8] plot[domain=-2.8:2.8,samples=160]
      ({(exp(\x)+exp(-\x))/sqrt(5)},
       {(1.618034*exp(\x)-0.618034*exp(-\x))/sqrt(5)});
    \draw[BLorange!45,line width=1.6pt,opacity=.8] plot[domain=-2.8:2.8,samples=160]
      ({(exp(\x)-exp(-\x))/sqrt(5)},
       {(1.618034*exp(\x)+0.618034*exp(-\x))/sqrt(5)});
    \draw[black!70,densely dotted,line width=.8pt]
      plot[domain=-2.8:2.8,samples=160]
      ({1.118034*(exp(\x)-exp(-\x))/sqrt(5)},
       {1.118034*(1.618034*exp(\x)+0.618034*exp(-\x))/sqrt(5)});
  \end{scope}
  \draw[bl axis] (-3.3,0)--(3.75,0) node[right] {$x$};
  \draw[bl axis] (0,-2.35)--(0,5.6) node[above] {$y$};
  \foreach \p in {(2,-1),(1,0),(1,1),(2,3)}
    \fill[BLblue] \p circle[radius=2pt];
  \foreach \p in {(-3,2),(-1,1),(0,1),(1,2),(3,5)}
    \node[bl upper vertex] at \p {};
  \node[below left] at (0,0) {$O$};
  \node[above right,BLblue] at (1,0) {$A_0$};
  \node[right,BLblue] at (1,1) {$A_1$};
  \node[right,BLblue] at (2,3) {$A_2$};
  \node[right,BLblue] at (2,-1) {$A_{-1}$};
  \node[below right,BLorange] at (0,1) {$B_0$};
  \node[above left,BLorange] at (1,2) {$B_1$};
  \node[above left,BLorange] at (3,5) {$B_2$};
  \node[below,BLorange] at (-1,1) {$B_{-1}$};
  \node[above,BLorange] at (-3,2) {$B_{-2}$};
\end{tikzpicture}%
}
\newcommand{\CentredEllipseFigure}{%
\begin{tikzpicture}[scale=1.05,font=\small]
  \path[use as bounding box] (-2,-1.45) rectangle (2.4,1.55);
  \draw[bl axis] (-1.9,0)--(2.1,0) node[right] {$x$};
  \draw[bl axis] (0,-1.3)--(0,1.4) node[above] {$y$};
  \draw[bl curve] plot[domain=0:6.2832,samples=120]
     ({1.6*cos(\x r)},{.9*sin(\x r)});
  \draw[bl dual] plot[domain=0:6.2832,samples=120]
     ({-sin(\x r)/.9},{cos(\x r)/1.6});
  \draw[bl support] (2.3773,-.0441)--(.0817,1.21);
  \fill[BLblue] (1.1147,.6456) circle[radius=1.6pt];
  \node[bl upper vertex] at (-.7971,.4354) {};
  \node[above right,BLblue] at (1.1147,.6456) {$X$};
  \node[above left,BLorange] at (-.7971,.4354) {$X^\star$};
  \fill[black] (0,0) circle[radius=1pt];
  \node[below left] at (0,0) {$O$};
\end{tikzpicture}%
}
\newcommand{\FocalEllipseFigure}{%
\begin{tikzpicture}[scale=.82,font=\small]
  \path[use as bounding box] (-1.45,-2.05) rectangle (3.55,2.1);
  \draw[bl axis] (-1.35,0)--(3.35,0) node[right] {$x$};
  \draw[bl axis] (0,-1.95)--(0,2.0) node[above] {$y$};
  \draw[bl curve] plot[domain=0:6.2832,samples=120]
     ({2*cos(\x r)+1},{1.7320508*sin(\x r)});
  \draw[bl dual] (0,-.33333) circle[radius=.66667];
  \fill[BLorange] (0,-.33333) circle[radius=.9pt];
  \draw[bl support] (2.8432,1.2378)--(.7927,1.9282);
  \fill[BLblue] (1.7247,1.6143) circle[radius=1.6pt];
  \node[bl upper vertex] at (-.4556,.1534) {};
  \node[above right,BLblue] at (1.7247,1.6143) {$X$};
  \node[above left,BLorange] at (-.4556,.1534) {$X^\star$};
  \fill[black] (0,0) circle[radius=1pt];
  \fill[black] (2,0) circle[radius=.8pt];
  \node[below right] at (0,0) {$O$};
\end{tikzpicture}%
}
\newcommand{\OutsideCircleFigure}{%
\begin{tikzpicture}[scale=.62,font=\small]
  \path[use as bounding box] (-3.3,-2.75) rectangle (3.4,2.85);
  \begin{scope}
    \clip (-3.2,-2.6) rectangle (3.3,2.7);
    \draw[bl support] (-3.2,-1.8475)--(3.3,1.9053);
    \draw[bl support] (-3.2,1.8475)--(3.3,-1.9053);
    \draw[bl dual] plot[domain=-1.97:1.97,samples=160]
      ({-sin(\x r)/(1+2*cos(\x r))},{cos(\x r)/(1+2*cos(\x r))});
    \draw[bl dual] plot[domain=2.17:4.11,samples=160]
      ({-sin(\x r)/(1+2*cos(\x r))},{cos(\x r)/(1+2*cos(\x r))});
  \end{scope}
  \draw[bl axis] (-3.2,0)--(3.35,0) node[right] {$x$};
  \draw[bl axis] (0,-2.6)--(0,2.75) node[above] {$y$};
  \draw[bl curve] (2,0) circle[radius=1];
  \fill[black] (0,0) circle[radius=1.1pt];
  \node[below left] at (0,0) {$O$};
  \node[BLblue] at (2.25,-1.25) {$K$};
  \node[BLorange] at (-1.25,2.2) {$K^\star$};
\end{tikzpicture}%
}
\newcommand{\SpiralFigure}{%
\begin{tikzpicture}[scale=.86,font=\small]
  \path[use as bounding box] (-2.45,-1.95) rectangle (2.45,2.1);
  \begin{scope}
    \clip (-2.4,-1.9) rectangle (2.4,2.05);
    \draw[bl curve] plot[domain=-9.4:5.2,samples=260]
      ({exp(.18*\x)*cos(\x r)},{exp(.18*\x)*sin(\x r)});
    \draw[bl dual] plot[domain=-5.2:9.4,samples=260]
      ({1.016071*exp(-.18*\x)*cos((\x+1.392703) r)},
       {1.016071*exp(-.18*\x)*sin((\x+1.392703) r)});
    \draw[bl support] (1.488,-1.057)--(.538,1.79);
  \end{scope}
  \fill[BLblue] (.9602,.5246) circle[radius=1.6pt];
  \node[bl upper vertex] at (-.2938,.8809) {};
  \node[right,BLblue] at (.9602,.5246) {$X$};
  \node[above left,BLorange] at (-.2938,.8809) {$X^\star$};
  \fill[black] (0,0) circle[radius=1pt];
  \node[below] at (0,-.03) {$O$};
\end{tikzpicture}%
}

\newcommand{\SelfDualFigure}{%
\begin{tikzpicture}[scale=.95,font=\small]
  \path[use as bounding box] (-3.45,-.55) rectangle (3.45,3.45);
  \begin{scope}
    \clip (-3.3,-.35) rectangle (3.3,3.3);
    \BLLattice{-3}{3}{0}{3}
    \draw[bl curve] plot[domain=.41:4.2,samples=150]
      ({.816497*\x},{.577350/(\x*\x)});
    \draw[bl dual] plot[domain=.24:2.4,samples=150]
      ({-.577350*\x*\x},{.816497/\x});
    \draw[bl support] (-.3,2.1547)--(2.3,-1.5226);
  \end{scope}
  \draw[bl axis] (-3.3,0)--(3.35,0) node[right] {$x$};
  \draw[bl axis] (0,-.35)--(0,3.35) node[above] {$y$};
  \fill[BLblue] (.816497,.577350) circle[radius=1.7pt];
  \node[bl upper vertex] at (-.577350,.816497) {};
  \node[right,BLblue] at (.86,.60) {$X(1)$};
  \node[above left,BLorange] at (-.577350,.816497) {$X^\star(1)$};
  \node[BLblue] at (2.45,1.75) {$x^2y=\frac{2}{3\sqrt3}$};
  \node[BLorange] at (-2.3,1.75) {$-xy^2=\frac{2}{3\sqrt3}$};
  \node[below left] at (0,0) {$O$};
\end{tikzpicture}%
}

\newcommand{\RunningExampleFigure}{%
\begin{tikzpicture}[scale=.9,font=\small]
  \path[use as bounding box] (-2.2,-.75) rectangle (2.3,3.55);
  \begin{scope}
    \clip (-2.1,-.6) rectangle (2.2,3.4);
    \BLLattice{-2}{2}{0}{3}
    \draw[BLblue!35,line width=.5pt] (0,0)--(1,0);
    \draw[BLblue!35,line width=.5pt] (0,0)--(1,1);
    \draw[BLblue!35,line width=.5pt] (0,0)--(-1,3);
    \fill[BLblue!10] (0,0)--(1,1)--(-1,3)--cycle;
  \end{scope}
  \draw[bl axis] (-2.1,0)--(2.25,0) node[right] {$x$};
  \draw[bl axis] (0,-.6)--(0,3.45) node[above] {$y$};
  \draw[bl lower] (1,0)--(1,1)--(-1,3);
  \draw[bl upper] (0,1)--(-.5,.5);
  \foreach \p in {(1,0),(1,1),(-1,3)}
    \fill[BLblue] \p circle[radius=1.8pt];
  \foreach \p in {(0,1),(-.5,.5)}
    \node[bl upper vertex] at \p {};
  \fill[black] (0,0) circle[radius=1.1pt];
  \node[below left] at (0,0) {$O$};
  \node[below right,BLblue] at (1,0) {$A_0$};
  \node[right,BLblue] at (1,1) {$A_1$};
  \node[left,BLblue] at (-1,3) {$A_2$};
  \node[above right,BLorange] at (0,1) {$B_0$};
  \node[left,BLorange] at (-.5,.5) {$B_1$};
  \node[BLblue] at (-.28,1.55) {$\lambda_1$};
\end{tikzpicture}%
}

\definecolor{BLgreen}{RGB}{52,116,91}
\newcommand{\KeplerHodographFigure}{%
\begin{tikzpicture}[scale=.95,font=\small]
  \begin{scope}
    \path[use as bounding box] (-2.45,-2.35) rectangle (1.45,2.45);
    \begin{scope}
      \clip (-2.35,-2.2) rectangle (1.35,2.2);
      \draw[BLblue,line width=1.1pt] plot[domain=0:6.2832,samples=150]
        ({cos(\x r)/(1+.5*cos(\x r))},{sin(\x r)/(1+.5*cos(\x r))});
      \draw[BLgreen,line width=1.1pt] plot[domain=-2.45:2.45,samples=150]
        ({cos(\x r)/(1+cos(\x r))},{sin(\x r)/(1+cos(\x r))});
      \draw[BLorange,line width=1.1pt] plot[domain=-1.8:1.8,samples=150]
        ({cos(\x r)/(1+2*cos(\x r))},{sin(\x r)/(1+2*cos(\x r))});
    \end{scope}
    \draw[bl axis] (-2.35,0)--(1.4,0) node[right] {$x$};
    \draw[bl axis] (0,-2.2)--(0,2.3) node[above] {$y$};
    \fill[black] (0,0) circle[radius=1.2pt];
    \node[below left] at (0,0) {$O$};
    \node at (-.5,-2.6) {(a) orbits $X$};
  \end{scope}
  \begin{scope}[xshift=5.2cm,yshift=-.55cm]
    \path[use as bounding box] (-1.7,-1.8) rectangle (2.1,3.1);
    \draw[bl axis] (-1.6,0)--(1.9,0) node[right] {$x$};
    \draw[bl axis] (0,-.75)--(0,3.15) node[above] {$y$};
    \draw[BLblue,line width=1.1pt] (0,.5) circle[radius=1];
    \draw[BLgreen,line width=1.1pt] (0,1) circle[radius=1];
    \draw[BLorange,line width=.6pt,densely dashed] (0,2) circle[radius=1];
    \draw[BLorange,line width=1.1pt] plot[domain=-2.08:2.08,samples=120]
      ({-sin(\x r)},{2+cos(\x r)});
    \draw[black!55,densely dotted,line width=.6pt] (0,0)--(.866,1.5);
    \draw[black!55,densely dotted,line width=.6pt] (0,0)--(-.866,1.5);
    \fill[black] (0,0) circle[radius=1.2pt];
    \node[below right] at (0,0) {$O$};
    \foreach \c in {.5,1,2} \fill[black!60] (0,\c) circle[radius=.8pt];
    \node at (.15,-2.05) {(b) hodographs $X^\star$};
  \end{scope}
\end{tikzpicture}%
}

\newtheorem{theorem}{Theorem}[section]
\newtheorem{proposition}[theorem]{Proposition}
\newtheorem{corollary}[theorem]{Corollary}
\theoremstyle{definition}
\newtheorem{definition}[theorem]{Definition}
\newtheorem{example}[theorem]{Example}
\theoremstyle{remark}
\newtheorem{remark}[theorem]{Remark}
\DeclareMathOperator{\conv}{conv}
\DeclareMathOperator{\Area}{Area}
\DeclareMathOperator{\il}{l\ell}
\DeclareMathOperator{\lsin}{lsin}

\DeclareMathOperator{\LLS}{LLS}
\newcommand{\Z}{\mathbb Z}
\newcommand{\R}{\mathbb R}
\newcommand{\SL}{\operatorname{SL}}
\newcommand{\GL}{\operatorname{GL}}
\numberwithin{equation}{section}

\title{On Continued Fraction Duality}
\author{Maxim Arnold}
\author{Oleg Karpenkov}
\date{\today}

\begin{document}

\begin{abstract}
Fix a point $O$ of the plane, the {\it observer}. The area form assigns to
every line avoiding $O$ a dual point and to every point a dual line. We
show that this elementary duality explains several facts about continued
fractions, curves and central motions at once. For a broken line it
exchanges vertices and edges, and it acts on the lattice length--sine
(LLS) sequence by a shift and a change of sign; the vertices of a broken
line and of its dual are the even and odd convergents of the corresponding
continued fraction. For lattice sails it shows that the two sails adjacent
to a ray are dual to each other, so that integer lengths and integer sines
are interchanged. For smooth curves it exchanges the areal and angular
densities. We conclude with applications of this duality to Kepler's law and the description of curves
that are self-dual with respect to the observer.
\end{abstract}

\maketitle

\section*{Introduction}
\label{sec:intro}

Continued fractions have a beautiful geometric interpretation, which goes
back to F.~Klein. The ray $y=\alpha x$, $x\ge0$, divides the first
quadrant into two angles. The boundaries of the convex hulls of the
integer points in these two angles are broken lines, the {\it sails}, and
their vertices are the convergents of $\alpha$: the even convergents on
one side of the ray and the odd convergents on the other. The elements of
the continued fraction of $\alpha$ are read off from the sails as the
integer lengths of their edges and the integer sines of the angles at their
vertices~\cite{Karpenkov2022}.

A remarkable feature of this picture is the
{\it edge--angle duality}: the integer length of every edge of one sail
coincides with the integer sine of the corresponding angle of the other
sail~\cite[Corollary~3.7 and Theorem~3.8]{Karpenkov2022}.

\vspace{2mm}

In this paper we show that the edge--angle duality is a shadow of a very
simple projective construction. Put the observer $O$ at the origin. To a
point $P\ne O$ we assign the line
\[
 P^\star=\{Y:\det(P,Y)=1\},
\]
and to a line $\ell$ not passing through $O$ the point $\ell^\star$ such
that $\ell=\{X:\det(X,\ell^\star)=1\}$. This {\it observer duality} is
invariant under $\SL(2,\R)$, so it respects integer geometry. It turns out
that it sends the edges of one sail exactly to the vertices of the other
sail.

\vspace{2mm}

The observer duality makes sense for arbitrary broken lines and for smooth
curves, and here a second, mechanical, interpretation appears.
In~\cite{Karpenkov2011} the LLS sequences of sails were extended to
arbitrary broken lines seen from a point $O$, and their smooth limit gave
two densities along a curve, the {\it areal} density $\lambda$ and the
{\it angular} density $\theta$. The areal density is a clock: a particle
that moves so that $\lambda\,dt$ is its time sweeps area at a constant
rate, i.e., it obeys Kepler's second law with respect to~$O$.

We show that
the dual curve is the velocity hodograph of this motion, and that the
angular density measures the central force. In particular, Newton's
inverse-square law corresponds to the case when the dual curve is a
circle.

\subsection*{Main results}
Let us briefly describe the main statements.
\begin{itemize}
\item {\it Broken lines.} The dual of a broken line
$A_0A_1\ldots A_{n+1}$ is the broken line $B_0\ldots B_n$ formed by the
dual points of its edges. The two broken lines satisfy the discrete frame
equations
\[
 A_{i+1}-A_i=\lambda_iB_i,\qquad B_i-B_{i-1}=\theta_iA_i,
\]
and duality shifts the LLS sequence and changes its sign:
\[ (\lambda_0,\theta_1,\ldots,\theta_n,\lambda_n)\mapsto
(-\theta_1,-\lambda_1,\ldots,-\lambda_{n-1},-\theta_n)
\]
(Theorem~\ref{thm:dual-lls}). The vertices of a broken line and of its
dual are the even and odd convergents of the corresponding continued
fraction (Theorem~\ref{thm:convergents}).

\item {\it Sails.} The sails of the two angles adjacent to a ray are dual
to each other (Theorems~\ref{thm:sail-duality} and
Corollary~\ref{cor:irrational-sails}).

\item {\it Smooth curves.} Tangent duality exchanges the two densities,
$(\lambda,\theta)\mapsto(-\theta,-\lambda)$, and a curve together with its
dual forms a unimodular frame with $X'=\lambda X^\star$ and
$(X^\star)'=\theta X$ (Theorem~\ref{thm:continuous-lls-duality}).

\item {\it Self-duality.} Curves that are $\SL(2,\R)$-equivalent to their
duals are described by a functional equation on $(\lambda,\theta)$
(Proposition~\ref{prop:lls-selfdual-criterion}). Although this notion is
more restrictive than projective self-duality, such curves still form
infinite-dimensional families.
\end{itemize}

\noindent In this paper we introduce lattice geometric point of view to classical notion of projective duality. The
$\SL(2,\R)$-equivariant transform $P\mapsto P^\star$ is at the same time
the duality between the two sails of a ray, the change from even to odd
convergents, the exchange of areal and angular densities, and the passage
from positions to velocities. We write the resulting frame equations for
arbitrary, non-lattice, broken lines and smooth curves, give their
mechanical meaning in the discrete setting
(Proposition~\ref{prop:discrete-kepler} and
Corollary~\ref{cor:constant-lls-conic}), and observe that self-duality
with respect to the observer, although more restrictive than projective
self-duality, still allows infinite-dimensional families of curves.

\subsection*{Organisation of the paper}
In Section~\ref{sec:prelim} we recall sails and LLS sequences, introduce
the observer duality, and show how it acts on LLS sequences of arbitrary
broken lines. Finally, we apply it to sails: we prove
that the two sails of a ray are dual to each other. Section~\ref{sec:continuous-lls} is dedicated to
smooth curves: we introduce the areal and angular densities, prove the
smooth duality theorem, and compute several examples, including the duals
of conics. In Section~\ref{sec:kepler} we interpret all this mechanically
and derive Kepler's laws. Finally, in Section~\ref{sec:selfdual} we study
curves that are self-dual with respect to the observer.

\vspace{2mm}

{\noindent\bf Conventions.} We work in an oriented plane, put the observer
at the origin $O$, and identify points with their position vectors. We
write $\det(u,v)$ for the oriented area of the parallelogram spanned by $u$
and $v$. Continued
fractions are written as $[a_0;a_1:a_2:\cdots:a_n]$, as
in~\cite{Karpenkov2022}. A prime denotes the derivative with respect to
the parameter currently in use, and Kepler time is denoted by $\tau$.

\subsection*{Acknowledgements}
M.A. is grateful to MPIM Bonn for its hospitality during his stay
there in October 2026. O.K. is supported by the XTX Markets Grant. M.A. is partially supported by Simons Travel Grant MPS-TSM-00013259.

\subsection*{Use of AI tools}
This manuscript was prepared with extensive use of AI language models
(OpenAI's ChatGPT and Anthropic's Claude) for drafting, editing and
checking computations. The authors take full responsibility for its
content.

\section{Sails, LLS sequences, and observer duality}
\label{sec:prelim}

In this section we recall the notions of sails and LLS sequences, first
for integer angles and then for arbitrary broken lines. Then we introduce
the observer duality and show how it acts on LLS sequences. For completeness of exposition we supplement all these classic results with short proofs.

\subsection{Integer angles and sails}

Recall that a point of $\R^2$ is {\it integer} if it belongs to $\Z^2$.
The {\it integer length} $\il(AB)$ of a segment with integer endpoints is
the number of integer points on it minus one. For instance, the segment
from $(0,0)$ to $(2,4)$ has integer length $2$.

An {\it angle}
$\gamma=\angle ABC$ is the convex hull of the rays $BA$ and $BC$, with
opening in $(0,\pi)$; note that the order of the edges is important. It is
{\it integer} if $B\in\Z^2$, and {\it rational} if moreover both its edges
contain integer points other than~$B$. The {\it integer sine} of a
rational angle is $\lsin\gamma=|\det(u,v)|$, where $u$ and $v$ are the
primitive integer vectors along its edges~\cite[Chapters~4--5]{Karpenkov2022}.
Integer lengths and integer sines are invariant under {\it integer
congruences}, i.e., under the affine maps $X\mapsto MX+w$ with
$M\in\GL(2,\Z)$ and $w\in\Z^2$.

\begin{definition}\label{def:sail}
The boundary of the convex hull
\[
 K(\gamma)=\conv\bigl((\gamma\cap\Z^2)\setminus\{B\}\bigr)
\]
of all integer points of an integer angle $\gamma$ except its vertex $B$
is called the {\it sail} of $\gamma$. We usually omit the two unbounded
rays of the sail contained in the edges of $\gamma$.
\end{definition}

The sail of a rational angle is a finite broken line; for an angle with
irrational edges the sail is one-side or two-side infinite. Let
$A_0,\ldots,A_{n+1}$ be the consecutive vertices of the sail of a rational
angle with vertex~$B$. Then every edge of the sail is at unit integer
distance from~$B$, and the {\it LLS sequence} ({\it lattice length sine
sequence}) of $\gamma$ is
\begin{equation}\label{eq:lls-indexing}
 (a_0,a_1,\ldots,a_{2n}),\qquad
 a_{2i}=\il(A_iA_{i+1}),\qquad
 a_{2i-1}=\lsin\angle A_{i-1}A_iA_{i+1}.
\end{equation}
So the even elements of the LLS sequence are the integer lengths of the
edges of the sail, while the odd elements are the integer sines of the
angles at its vertices.

For the angle with edges spanned by $(1,0)$ and
$(1,\alpha)$, where $\alpha\ge1$, the LLS sequence is the sequence of
elements of the odd regular continued fraction
$\alpha=[a_0;a_1:\cdots:a_{2n}]$; the same is true for irrational $\alpha$
with an infinite sequence~\cite[Theorem~3.1 and Corollary~3.7]{Karpenkov2022}.

\begin{figure}[htbp]
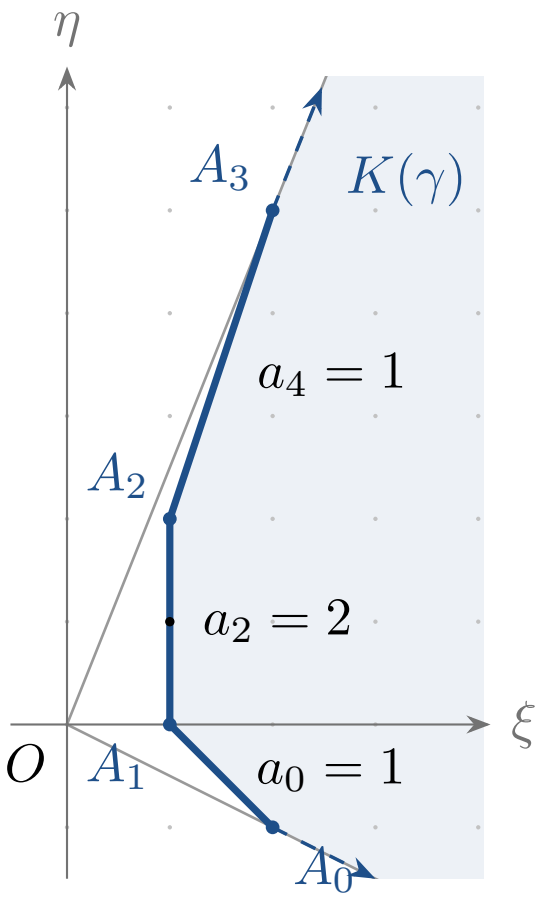

\centering
\SingleSailFigure
\caption{The sail of Example~\ref{ex:sail-12-7} in the coordinates
$(\xi,\eta)=(2x-y,y-x)$.}
\label{fig:lls-sail}
\end{figure}

\begin{example}\label{ex:sail-12-7}
Consider the angle with vertex $O$ and edges passing through $(1,0)$ and
$(7,12)$. Its sail has four vertices
\[
 A_0=(1,0),\quad A_1=(1,1),\quad A_2=(3,5),\quad A_3=(7,12).
\]
The edge vectors $A_1-A_0=(0,1)$, $A_2-A_1=(2,4)$ and $A_3-A_2=(4,7)$
have integer lengths $1$, $2$ and $1$, and the integer sines of the angles
at $A_1$ and $A_2$ are
\[
 |\det\bigl((0,1),(1,2)\bigr)|=1\qquad\hbox{and}\qquad
 |\det\bigl((1,2),(4,7)\bigr)|=1.
\]
Hence the LLS sequence is $(1,1,2,1,1)$, and indeed
\[
 \frac{12}{7}=1+\cfrac{1}{1+\cfrac{1}{2+\cfrac{1}{1+\cfrac11}}}=[1;1:2:1:1].
\]
In Figure~\ref{fig:lls-sail} we show this sail in the integer coordinates
$(\xi,\eta)=(2x-y,y-x)$.
\end{example}

\subsection{LLS sequences of broken lines}

Following~\cite[Section~2]{Karpenkov2011} (see
also~\cite[Chapter~15]{Karpenkov2022}), let us extend the notion of LLS
sequences to arbitrary broken lines. The elements are now real numbers,
and integer lengths and sines are replaced by determinants.

\begin{definition}\label{def:lls}
{\rm (\cite[Section~2]{Karpenkov2011},
\cite[Definition~15.7]{Karpenkov2022}.)}
Let $\mathbf A=A_0A_1\ldots A_{n+1}$ be a broken line, and let the observer
$O$ lie on none of the lines $A_iA_{i+1}$. Set
\[
 \lambda_i=\det(A_i,A_{i+1}),\qquad
 \theta_i=
 \frac{\det(A_{i-1}-A_i,A_{i+1}-A_i)}{\lambda_{i-1}\lambda_i}.
\]
The sequence
\[
 \LLS_O(\mathbf A)=(a_0,a_1,\ldots,a_{2n})
 =(\lambda_0,\theta_1,\lambda_1,\ldots,\theta_n,\lambda_n)
\]
is called the {\it LLS sequence} of $\mathbf A$ with respect to $O$. We
call $\lambda_i\ne0$ the {\it areal elements} and $\theta_i\in\R$ the
{\it angular elements} of $\mathbf A$, and $[a_0;a_1:\cdots:a_{2n}]$ the
{\it continued fraction} of $\mathbf A$; since some intermediate
denominators may vanish, we understand it as the value
$p_{2n}/q_{2n}\in\R\cup\{\infty\}$ of Section~\ref{ssec:convergents}.
\end{definition}

Let us explain the meaning of the signs. The areal element
$\lambda_i=2\Area(OA_iA_{i+1})$ is twice the oriented area of the triangle
seen by the observer. It is positive when the edge is traversed
counterclockwise around $O$.

Now let two consecutive edges be traversed counterclockwise. Then the
angular element $\theta_i$ is positive when the broken line turns right at
$A_i$, away from $O$, so that it is convex towards $O$ as a sail is; it is
negative when the line turns left, towards $O$, as a circle around $O$
does. In particular, for the counterclockwise sail of an integer angle
with vertex $O$ all $\lambda_i$ and $\theta_i$ are positive integers, and
Definition~\ref{def:lls} gives the usual LLS
sequence~\eqref{eq:lls-indexing}~\cite[Proposition~15.8]{Karpenkov2022}.

\begin{figure}[htbp]
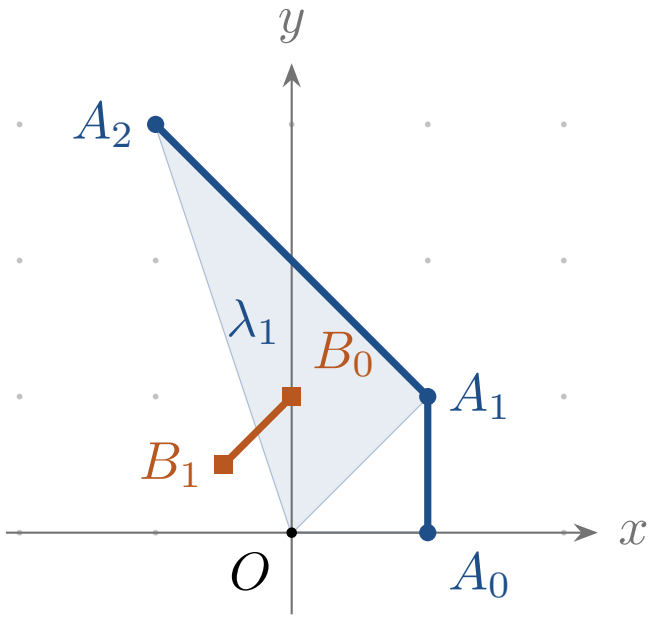

\centering
\RunningExampleFigure
\caption{The broken line of Examples~\ref{ex:running}
and~\ref{ex:running-dual} (blue) and its dual (orange).}
\label{fig:running}
\end{figure}

\begin{example}\label{ex:running}
Consider the broken line with vertices $$A_0=(1,0), \quad A_1=(1,1), \quad 
\hbox{and}
\quad A_2=(-1,3)
$$
(see Figure~\ref{fig:running}). We have
\[
 \lambda_0=\det\bigl((1,0),(1,1)\bigr)=1,\qquad
 \lambda_1=\det\bigl((1,1),(-1,3)\bigr)=4;
\]
so the shaded triangle $OA_1A_2$ in Figure~\ref{fig:running} has area
$\lambda_1/2=2$. Further,
\[
 \theta_1=\frac{\det(A_0-A_1,A_2-A_1)}{\lambda_0\lambda_1}
 =\frac{\det\bigl((0,-1),(-2,2)\bigr)}{4}=-\frac12.
\]
The angular element is negative, since the broken line turns left, towards
$O$, at $A_1$. The continued fraction of this broken line is
\[
 [1;-\tfrac12:4]=1+\cfrac{1}{-\frac12+\cfrac14}=-3,
\]
which is exactly the slope of the last vertex $A_2=(-1,3)$. This is not a
coincidence, as we will see in Theorem~\ref{thm:convergents}.
\end{example}

LLS sequences behave very simply under linear maps.

\begin{proposition}\label{rem:gl-action}
{\rm (\cite[Proposition~2.3]{Karpenkov2011},
\cite[Proposition~15.9]{Karpenkov2022}.)}
Let $M\in\GL(2,\R)$ and $\delta=\det M$. Then
$$
\lambda_i(M\mathbf A)=\delta\lambda_i(\mathbf A)\quad  
\hbox{and} \quad 
\theta_i(M\mathbf A)=\delta^{-1}\theta_i(\mathbf A).
$$
In particular,
LLS sequences are invariant under $\SL(2,\R)$.
\qed
\end{proposition}

\subsection{Duality with respect to an observer}
\label{ssec:duality-observer}

Now we come to the main construction of this paper.

\begin{definition}\label{def:duality}
To every point $P\ne O$ we assign the {\it dual line}
\[
 P^\star=\{Y:\det(P,Y)=1\},
\]
and to every line $\ell$ not passing through $O$ the {\it dual point}
$\ell^\star$ defined by
\[
 \ell=\{X:\det(X,\ell^\star)=1\}.
\]
\end{definition}

For instance, the dual line of $P=(1,0)$ is the horizontal line $y=1$, and
the dual point of the vertical line $x=1$ is $(0,1)$; indeed,
$$
\det((1,y),(0,1))=1
$$
for every $y$. In general, $\ell^\star$ is the
vector parallel to $\ell$ whose length is the reciprocal of the distance
from $O$ to $\ell$; it points in the direction in which $\ell$ goes
counterclockwise around $O$.

\vspace{2mm}

Let us list the basic properties of the observer duality.

\vspace{1mm}

\begin{itemize}
 \item {\it Incidence:} $P\in\ell$ if and only if $\ell^\star\in P^\star$,
 and both conditions mean that $\det(P,\ell^\star)=1$.

 \vspace{1mm}

 \item {\it Biduality:} $(P^\star)^\star=-P$ and $(\ell^\star)^\star=-\ell$.

\vspace{1mm}

 \item {\it Equivariance:} $(MP)^\star=M(P^\star)$ and
 $(M\ell)^\star=M\ell^\star$ for $M\in\SL(2,\R)$; more generally,
 $(M\ell)^\star=M\ell^\star/\det M$ for $M\in\GL(2,\R)$.

 \vspace{1mm}

 \item {\it Infinity:} as $\ell$ approaches a line through $O$, the point
 $\ell^\star$ tends to infinity along that line; we set the dual of the
 line at infinity to be $O$.
\end{itemize}

\vspace{1mm}

In homogeneous coordinates the point $[p_1:p_2:1]$ is sent to the line
$-p_2y_1+p_1y_2-y_3=0$.

Let \(
 J=\begin{pmatrix}0&-1\\1&0\end{pmatrix}
\). Then one has $\det(P,Y)=JP\cdot Y$, the observer duality
is the composition of the rotation $J$ with the polarity
$D\mapsto\{Y:D\cdot Y=1\}$ in the unit circle.

Let us now apply the duality to broken lines.

\begin{definition}\label{def:dual-broken-line}
Let $\mathbf A=A_0\ldots A_{n+1}$ ($n\ge0$) be a broken line whose edge
lines $\ell_i=A_iA_{i+1}$ do not pass through $O$. The broken line
\[
 \mathbf A^\star=B_0B_1\ldots B_n,\qquad\hbox{where } B_i=\ell_i^\star,
\]
is called the {\it dual broken line} of $\mathbf A$.
\end{definition}

Since $\det(A_i,B_i)=\det(A_{i+1},B_i)=1$, we have
$\det(A_{i+1}-A_i,B_i)=0$, and therefore
\begin{equation}\label{eq:determinant-dual}
 B_i=\frac{A_{i+1}-A_i}{\lambda_i}.
\end{equation}
By incidence, the edge $B_{i-1}B_i$ lies on the dual line $A_i^\star$. So
the vertices of $\mathbf A$ correspond to the edges of $\mathbf A^\star$,
and vice versa.

\begin{theorem}\label{thm:dual-lls}
Let $\mathbf A$ be a broken line with $\LLS_O(\mathbf A)
=(\lambda_0,\theta_1,\lambda_1,\ldots,\theta_n,\lambda_n)$, and let
$\mathbf A^\star=B_0\ldots B_n$ be its dual. Then
\begin{equation}\label{eq:discrete-lls-frame}
 A_{i+1}-A_i=\lambda_iB_i,\qquad
 B_i-B_{i-1}=\theta_iA_i,\qquad
 \det(A_i,B_i)=\det(A_{i+1},B_i)=1.
\end{equation}
If all $\theta_i\ne0$, then
\begin{equation}\label{eq:discrete-lls-exchange}
 \LLS_O(\mathbf A^\star)
 =(-\theta_1,-\lambda_1,-\theta_2,\ldots,-\lambda_{n-1},-\theta_n),
\end{equation}
i.e., 
$$
a_k(\mathbf A^\star)=-a_{k+1}(\mathbf A),\quad \hbox{and}
\quad
\mathbf A^{\star\star}=(-A_1)(-A_2)\ldots(-A_n).
$$
\end{theorem}

\begin{proof}
The first relation is~\eqref{eq:determinant-dual}. Since
$\det(A_i,B_{i-1})=\det(A_i,B_i)=1$, the difference $B_i-B_{i-1}$ is
parallel to $A_i$. Let also $B_i-B_{i-1}=cA_i$. Hence
$$
\det(B_{i-1},B_i)=c\cdot \det(B_{i-1},A_i)=-c.
$$
Therefore
\[
 \det(A_{i-1}{-}A_i,A_{i+1}{-}A_i)
 =\det(-\lambda_{i-1}B_{i-1},\lambda_iB_i)
 =-\lambda_{i-1}\lambda_i\det(B_{i-1},B_i)
 =c\,\lambda_{i-1}\lambda_i.
\]
So $c=\theta_i$. For the dual broken line we have
$$
\det(B_i,B_{i+1})=\theta_{i+1}\det(B_i,A_{i+1})=-\theta_{i+1},
$$
which
gives its areal elements, and
\[
 \frac{\det(B_{i-1}{-}B_i,B_{i+1}-B_i)}
      {\det(B_{i-1},B_i)\det(B_i,B_{i+1})}
 =\frac{\det(-\theta_iA_i,\theta_{i+1}A_{i+1})}{\theta_i\theta_{i+1}}
 =-\lambda_i,
\]
which gives its angular elements. Finally, by~\eqref{eq:determinant-dual}
applied to $\mathbf A^\star$, the $i$-th vertex of $\mathbf A^{\star\star}$
is 
$$
\frac{1}{\det(B_{i-1},B_i)}(B_i-B_{i-1})=\frac{1}{-\theta_i}(\theta_iA_i)=-A_i.
$$
\end{proof}

In other words, duality shifts the LLS sequence by one position and changes
its sign: areal and angular elements exchange their roles.

\begin{example}\label{ex:running-dual}
Let us return to the broken line of Example~\ref{ex:running}.
By~\eqref{eq:determinant-dual},
\[
 B_0=\frac{A_1-A_0}{\lambda_0}=(0,1),\qquad
 B_1=\frac{A_2-A_1}{\lambda_1}=\Bigl(-\frac12,\frac12\Bigr).
\]
We have $B_1-B_0=-\frac12(1,1)=\theta_1A_1$; so the dual segment $B_0B_1$
is parallel to $OA_1$, as one sees in Figure~\ref{fig:running}. The LLS
sequence of the dual broken line consists of the single areal element
$\det(B_0,B_1)=\frac12=-\theta_1$, in accordance with
Theorem~\ref{thm:dual-lls}.
\end{example}

\begin{figure}[htbp]
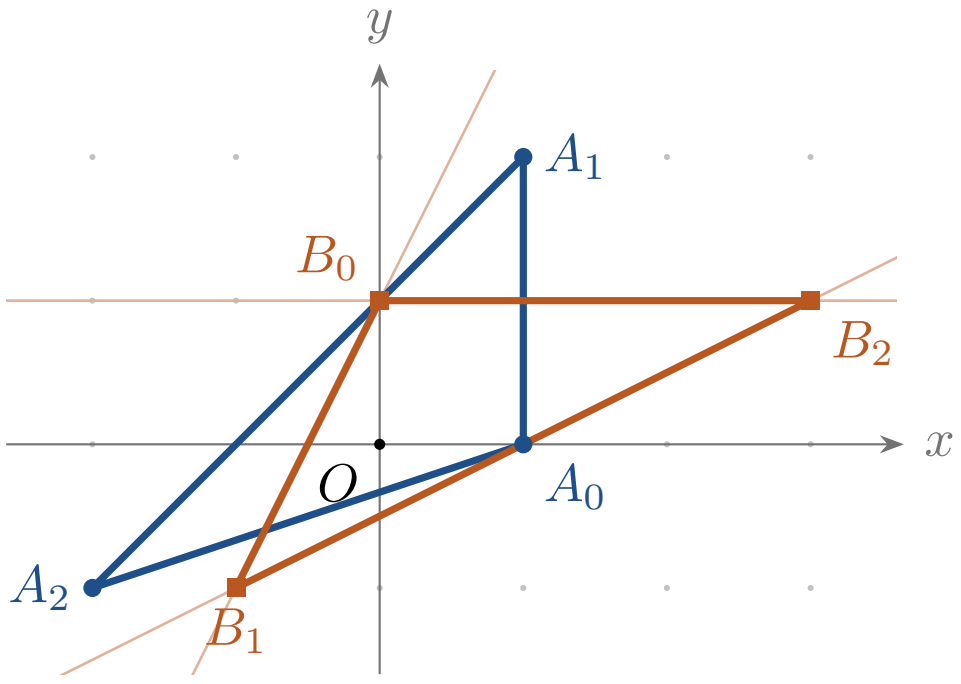

\centering
\TriangleDualFigure
\caption{The triangle of Example~\ref{ex:triangle} (blue) and its dual
triangle (orange).}
\label{fig:triangle}
\end{figure}

\begin{example}\label{ex:triangle}
The broken line with LLS sequence $(2,-1,3,-2,1)$ starting at $A_0=(1,0)$
with $B_0=(0,1)$ (see~\cite[Example~2.9]{Karpenkov2011}) has
vertices
\[
 A_0=(1,0),\quad A_1=(1,2),\quad A_2=(-2,-1),\quad A_3=(1,0).
\]
It closes up into a triangle around $O$; correspondingly,
$[2;-1:3:-2:1]=0$ is the slope of $A_3$. The dual broken line is the
triangle
\[
 B_0=(0,1),\quad B_1=(-1,-1),\quad B_2=(3,1)
\]
with LLS sequence $(1,-3,2)=(-\theta_1,-\lambda_1,-\theta_2)$. If we also
take the closing angles into account, we get the cyclic LLS sequences
$$
(2,-1,3,-2,1,-3), \quad  \hbox{and} (1,-3,2,-1,3,-2).
$$
All angular elements are
negative, since both triangles go around $O$.

In Figure~\ref{fig:triangle} the thin orange lines are the edge lines of
the dual triangle. By incidence, they are the dual lines of the vertices
of the original triangle: 

$$B_0B_1\subset A_1^\star, \quad 
B_1B_2\subset A_2^\star, \quad \hbox{and} 
\quad 
B_2B_0\subset A_0^\star.
$$
\end{example}

\subsection{Convergents of broken lines}\label{ssec:convergents}

Recall that for real numbers $a_0,a_1,\ldots,a_{2n}$ the numerators and
denominators of the convergents are defined by
\begin{equation}
\label{eq:convergents}
     (p_{-2},q_{-2})=(0,1),\quad (p_{-1},q_{-1})=(1,0),\quad
 \begin{cases}
     p_k=a_kp_{k-1}+p_{k-2}\\ q_k=a_kq_{k-1}+q_{k-2}
 \end{cases},\quad k\in\mathbb{N}.
\end{equation}

They are continuants of $(a_0,\ldots,a_k)$ and $(a_1,\ldots,a_k)$,
respectively (see~\cite[Section~2.3]{Karpenkov2011}
and~\cite[Section~1.3]{Karpenkov2022}); for ordinary continued fractions
$p_k/q_k=[a_0;a_1:\cdots:a_k]$. The following statement shows that the
vertices of a broken line and of its dual are the even and the odd
convergents.

\begin{theorem}\label{thm:convergents}
Let $a_0,a_2,\ldots,a_{2n}$ be nonzero and $(p_j,q_j)$ are defined by \eqref{eq:convergents}. The broken line with vertices
\[
 A_i=(q_{2i-2},p_{2i-2}),\qquad 0\le i\le n+1,
\]
has LLS sequence $(a_0,a_1,\ldots,a_{2n})$ with respect to $O$, and its
dual broken line has vertices
\[
 B_i=(q_{2i-1},p_{2i-1}),\qquad 0\le i\le n.
\]
Every broken line with this LLS sequence is the image of this one under a
unique element of $\SL(2,\R)$.
\end{theorem}

\begin{proof}
Put $\lambda_i=a_{2i}$ and $\theta_i=a_{2i-1}$, and take the initial
frame $A_0=(1,0)$, $B_0=(0,1)$. Then the recurrences for the even and odd
convergents are exactly the first two equations
in~\eqref{eq:discrete-lls-frame}. The identity
$$
q_{2i-2}p_{2i-1}-p_{2i-2}q_{2i-1}=1
$$
gives $\det(A_i,B_i)=1$; hence
$$
\det(A_i,A_{i+1})=a_{2i}\det(A_i,B_i)=a_{2i}, 
$$
and the computation in the
proof of Theorem~\ref{thm:dual-lls} gives $\theta_i=a_{2i-1}$.
Conversely, a broken line with this LLS sequence is determined
by~\eqref{eq:discrete-lls-frame} and by its initial frame $(A_0,B_0)$.
This frame has determinant~$1$, so it differs from the standard one by a
unique element of $\SL(2,\R)$.
\end{proof}

In particular, the slope of the last vertex $A_{n+1}$ is the continued
fraction 
$$
\frac{p_{2n}}{q_{2n}}=[a_0;a_1:\cdots:a_{2n}]
$$
of the broken line
(cf.~\cite[Theorem~2.5 and Corollary~2.6]{Karpenkov2011}
and~\cite[Theorem~15.10]{Karpenkov2022}), while $B_n$ has slope
$[a_0;a_1:\cdots:a_{2n-1}]$. The broken line closes up, $A_{n+1}=A_0$,
exactly when $q_{2n}=1$ and $p_{2n}=0$~\cite[Remark~2.8]{Karpenkov2011}.

For instance, in Example~\ref{ex:running} we have
$(a_0,a_1,a_2)=(1,-\frac12,4)$, and indeed
$(q_1,p_1)=(-\frac12,\frac12)=B_1$ and $(q_2,p_2)=(-1,3)=A_2$.

\subsection{Changes of observer}
\label{sec:observers}

The observer duality depends on the choice of the observer, but in a
controlled way: changing the observer acts by a projective transformation
of the dual plane.

\begin{proposition}\label{prop:observer}
Let $O'=O+h$. If a line has dual point $B_O$ with respect to $O$ (so that
$\det(X-O,B_O)=1$ on the line), then its dual point with respect to $O'$ is
\begin{equation}\label{eq:observer-change}
 B_{O'}=\frac{B_O}{1-\det(h,B_O)},
\end{equation}
provided the denominator is nonzero.
\end{proposition}

\begin{proof}
Substitute $X-O=(X-O')+h$ into $\det(X-O,B_O)=1$ and divide by
$1-\det(h,B_O)$. In homogeneous coordinates $B_O=(u,v)\mapsto[u:v:1]$ this
is the projective map $$
[u:v:w]\mapsto[u:v:w+h_2u-h_1v].
$$
\end{proof}

For instance, the line $x=1$ has dual point $(0,1)$ with respect to $O$,
and by~\eqref{eq:observer-change} it has dual point $(0,2)$ with respect
to $O'=(\frac12,0)$, in accordance with its distance $\frac12$ from $O'$.
The denominator vanishes exactly when the line passes through $O'$.

\subsection{Duality of sails}
\label{sec:duality}

In this section we show that the two sails of a ray are dual to each
other. Let us start with a simple observation. A convex polygonal set can
be described in two ways: by its vertices and its recession cone, or as an
intersection of half-planes. For the convex hull $K(\gamma)$ of a rational
angle $\gamma$ with vertex $O$ and sail $A_0,\ldots,A_{n+1}$ we have
\begin{equation}\label{eq:vertex-presentation}
 K(\gamma)=\conv\{A_0,\ldots,A_{n+1}\}+\gamma
 =\gamma\cap\bigcap_{i=0}^{n}\{X:\det(X,B_i)\ge1\},
\end{equation}
where $B_i=\ell_i^\star$ is the primitive integer vector along the edge
$A_iA_{i+1}$. The observer duality exchanges these two descriptions; as we
will see, it turns the half-plane description of one sail into the vertex
description of the other.

\subsection*{The lower and the upper sails}

\begin{figure}[htbp]
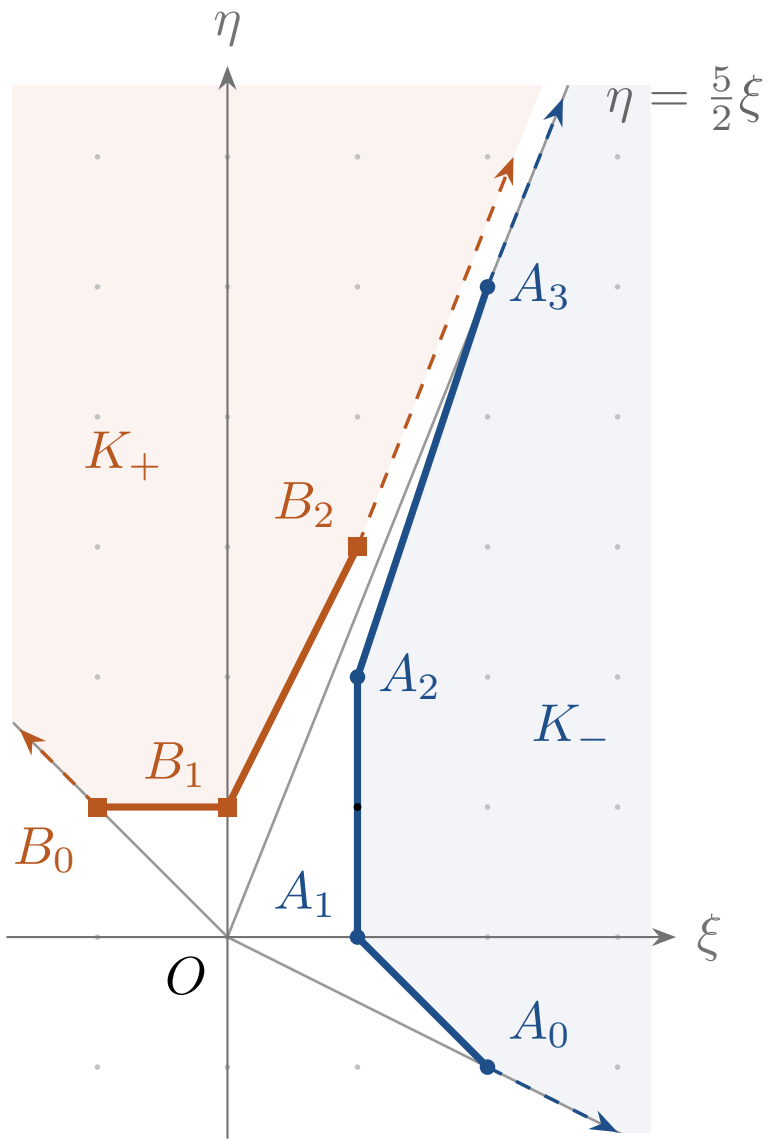

\centering
\SailPairFigure
\caption{The lower (blue) and the upper (orange) sails, in the coordinates $(\xi,\eta)=(2x-y,y-x)$.}
\label{fig:two-sails}
\end{figure}

Let $\alpha\ge1$ be rational, and let
$\alpha=[a_0;a_1:\cdots:a_{2n}]$ be its odd continued fraction with
positive integers $a_j$; such an expansion of odd length always exists,
since $[\ldots:a_k]=[\ldots:a_k-1:1]$ for $a_k>1$. Let us include the
ray of slope $\alpha$ in the lower angle and exclude it from the upper
one:
\begin{align*}
 C_-&=\{(x,y):x\ge0,\ 0\le y\le\alpha x\},\\
 K_-&=\conv\bigl((C_-\cap\Z^2)\setminus\{0\}\bigr),\\
 K_+&=\conv\{(x,y)\in\Z^2:x\ge0,\ y>\alpha x\}.
\end{align*}
The finite broken lines formed by the bounded edges of $K_-$ and $K_+$ are
called the {\it lower} and the {\it upper sails}. We allow broken lines
consisting of a single vertex (see Figure~\ref{fig:two-sails}).

\begin{theorem}[Duality of sails]\label{thm:sail-duality}
The vertices of the lower and the upper sails are
\begin{align*}
 A_i&=(q_{2i-2},p_{2i-2}), &&0\le i\le n+1,\\
 B_i&=(q_{2i-1},p_{2i-1}), &&0\le i\le n.
\end{align*}
The upper sail is the dual broken line of the lower sail: the lower edge
line $A_iA_{i+1}$ has the equation
\begin{equation}\label{eq:support-duality}
 \det(X,B_i)=1,
\end{equation}
and the upper edge line $B_{i-1}B_i$ is the dual line
$A_i^\star=\{Y:\det(A_i,Y)=1\}$. Consequently,
\[
 \il(B_iB_{i+1})=a_{2i+1},\qquad
 \lsin\angle B_{i-1}B_iB_{i+1}=a_{2i}.
\]
\end{theorem}

The description of the vertices is Klein's classical
theorem~\cite[Theorem~3.1 and Remark~3.2]{Karpenkov2022}, and the last
two formulae are the edge--angle duality~\cite[Corollary~3.7 and Theorem~3.8]{Karpenkov2022}.
The new point is that both are consequences of the observer duality. Since
the lower sail is classical, we only prove the statement on the upper
sail.

\begin{proof}
By Theorem~\ref{thm:convergents}, the dual of $A_0\ldots A_{n+1}$ is
$B_0\ldots B_n$, and by~\eqref{eq:discrete-lls-frame}
\[
 B_j-B_{j-1}=a_{2j-1}A_j,\qquad \det(A_j,A_{j+1})=a_{2j}>0.
\]
Let
\[
 P_+=\{Y=(u,v):u\ge0,\ \det(A_j,Y)\ge1,\ 1\le j\le n+1\}.
\]
Its boundary is the path that comes down the line $u=0$ to $B_0=(0,1)$,
follows $B_0\ldots B_n$ (the edge $B_{j-1}B_j$ lies on $A_j^\star$), and
leaves along the ray $B_n+tA_{n+1}\subset A_{n+1}^\star$. Indeed, the
successive directions $(0,-1),A_1,\ldots,A_{n+1}$ of this path turn left
($\det((0,-1),A_1)=1$ and $\det(A_j,A_{j+1})>0$) by less than $\pi$ in
total, so the path is convex. Hence the vertices of $P_+$ are
$B_0,\ldots,B_n$.

It remains to show that $P_+=K_+$. If $Y\in\Z^2$, $u\ge0$ and $v>\alpha u$,
then $\det(A_j,Y)$ is a positive integer, since $A_j$ lies in the closed
lower angle; so $K_+\subset P_+$. Conversely, the integer points
$B_j+k(0,1)+mA_{n+1}$ with $k,m\ge0$ satisfy $\det(A_{n+1},\cdot)\ge1$, so
they lie strictly above the ray of slope $\alpha$; their convex hull is
$P_+$. Finally, as $A_j$ and $B_j$ are primitive, the displayed relations
give 
$$
\il(B_{j-1}B_j)=a_{2j-1}
\quad \hbox{and} 
\quad \lsin\angle B_{j-1}B_jB_{j+1}=a_{2j}.
$$
\end{proof}

For irrational $\alpha$ the sails are infinite, and the same holds.

\begin{corollary}\label{cor:irrational-sails}
Let $\alpha=[a_0;a_1:a_2:\cdots]>1$ be irrational. Then the lower and the
upper sails are the infinite broken lines with vertices
$A_i=(q_{2i-2},p_{2i-2})$ and $B_i=(q_{2i-1},p_{2i-1})$, $i\ge0$, and the
upper sail is the dual of the lower one. In particular,
$$
\il(B_iB_{i+1})=a_{2i+1}\quad  
\hbox{and}  \quad \lsin\angle B_{i-1}B_iB_{i+1}=a_{2i}.
$$
\end{corollary}

\begin{proof}
The vertices are given by Klein's theorem~\cite[Theorem~3.1]{Karpenkov2022}.
The duality concerns finitely many vertices at a time, so it follows from
Theorem~\ref{thm:convergents} applied to $A_0\ldots A_{n+1}$ for every $n$.
\end{proof}

The minus signs in~\eqref{eq:discrete-lls-exchange} only record that the
upper sail $B_0,B_1,\ldots$ goes clockwise around $O$; for instance,
$\det(B_0,B_1)=-a_1<0$.

Figure~\ref{fig:two-sails} shows the two sails in the coordinates
$(\xi,\eta)=(2x-y,y-x)$ of Example~\ref{ex:sail-12-7}; the shaded regions
are $K_-$ and $K_+$.

\section{Smooth curves: areal and angular densities}
\label{sec:continuous-lls}

In this section we pass from broken lines to smooth curves. Inscribed
broken lines have LLS sequences, and in the limit their areal and angular
elements become two densities along the curve. The observer duality turns
into the duality between a curve and the curve formed by the dual points of
its tangent lines.

\subsection{Areal and angular densities}

Let $X:I\to\R^2$ be a smooth curve with
\[
 \det(X,X')\ne0,\qquad \det(X',X'')\ne0,
\]
i.e., no tangent line passes through $O$ and the curve has no inflection
points.

\begin{definition}\label{def:densities}
The {\it areal density} and the {\it angular density} of $X$ are
\begin{equation}\label{eq:continuous-lls}
 \lambda=\det(X,X'),\qquad
 \theta=-\frac{\det(X',X'')}{\det(X,X')^2}.
\end{equation}
\end{definition}

For instance, for the unit circle $X=(\cos t,\sin t)$ we have $\lambda=1$
and $\theta=-1$. These densities are the limits of the LLS elements of
inscribed broken lines. Indeed, let $A_i=X(t_i)$ with $t_{i+1}{-}t_i=h$.
The expansion
$$
\det(X(t{-}h){-}X(t),X(t{+}h){-}X(t))=-h^3\det(X'(t),X''(t))+o(h^3)
$$ 
gives
\begin{equation}\label{eq:lls-density-limit}
 \lambda_i=h\lambda(t_i)+o(h),\qquad
 \theta_i=h\theta(t_i)+o(h).
\end{equation}

In the Euclidean arclength $s$, with
signed curvature $\kappa=\det(X_s,X_{ss})$, we have
\begin{equation}\label{eq:kepler-curvature}
 \theta=-\frac{\kappa}{\lambda^2}
\end{equation}
(cf.~\cite[Proposition~3.3]{Karpenkov2011}). Under a reparametrisation
$t=\phi(s)$ with $\phi'\ne0$,
\begin{equation}\label{eq:continuous-lls-reparam}
 \widetilde\lambda(s)=\phi'(s)\lambda(\phi(s)),\qquad
 \widetilde\theta(s)=\phi'(s)\theta(\phi(s)).
\end{equation}
So $\lambda\,dt$ and $\theta\,dt$ are $\SL(2,\R)$-invariant $1$-forms on
the curve, and their ratio $\theta/\lambda$ is a function on the curve that
does not depend on the parametrisation. We will see in
Section~\ref{sec:kepler} that this ratio has a clear mechanical meaning.

\subsection{Tangent duality and reconstruction}

The {\it tangent dual} $X^\star$ of $X$ is the curve formed by the dual
points of the tangent lines of $X$. The following theorem is the smooth
counterpart of Theorem~\ref{thm:dual-lls}.

\begin{theorem}\label{thm:continuous-lls-duality}
The tangent dual of $X$ is
\begin{equation}\label{eq:smooth-tangent-dual}
 X^\star=\frac{X'}{\lambda}.
\end{equation}
The tangent line at $X(t)$ is $\{Z:\det(Z,X^\star(t))=1\}$, and the frame
$F=(X,X^\star)$ satisfies
\begin{equation}\label{eq:smooth-lls-frame}
 \det(X,X^\star)=1,\qquad X'=\lambda X^\star,\qquad (X^\star)'=\theta X.
\end{equation}
In the inherited parameter, duality acts on the densities by
\begin{equation}\label{eq:smooth-lls-exchange}
 (\lambda_{X^\star},\theta_{X^\star})=(-\theta,-\lambda),\qquad
 X^{\star\star}=-X.
\end{equation}
Conversely, every pair of smooth nowhere vanishing functions
$(\lambda,\theta)$ determines a curve with these densities, uniquely up to
$\SL(2,\R)$.
\end{theorem}

\begin{proof}
Set $Y=X'/\lambda$. Then 
$$
\det(X,Y)=1\quad  
\hbox{and} 
\quad \det(X',Y)=0,
$$
which gives the
description of the tangent line. Differentiating $\det(X,Y)=1$ we get
$\det(X,Y')=0$, so $Y'$ is parallel to $X$, and
$$
\det(Y,Y')=\det(X',X'')/\lambda^2=-\theta
$$ 
gives $Y'=\theta X$. Hence
$$
\lambda_Y=\det(Y,Y')=-\theta,
\quad 
\det(Y',Y'')=\theta^2\lambda, 
\quad \hbox{and} \quad 
\theta_Y=-\theta^2\lambda/\theta^2=-\lambda;
$$
the tangent dual of $Y$ is
$Y'/\lambda_Y=-X$.

Conversely, every solution of the traceless linear system
\begin{equation}\label{eq:smooth-frame-ode}
 F'=F\begin{pmatrix}0&\theta\\\lambda&0\end{pmatrix},
 \qquad F(t_0)\in\SL(2,\R),
\end{equation}
satisfies $\det F\equiv1$, and its columns $F=(X,Y)$
satisfy~\eqref{eq:smooth-lls-frame}. Hence the first column has densities
$(\lambda,\theta)$. Two choices of $F(t_0)$ differ by a unique element of
$\SL(2,\R)$.
\end{proof}

So equations~\eqref{eq:smooth-lls-frame}--\eqref{eq:smooth-lls-exchange}
are the smooth versions
of~\eqref{eq:discrete-lls-frame}--\eqref{eq:discrete-lls-exchange}. Note
that the dual frame is
\begin{equation}\label{eq:supplementary-frame}
 F^\star=(X^\star,-X)=FJ,
\end{equation}
so at every point the duality acts as the adjacent-angle operation
$(u,v)\mapsto(v,-u)$. 

\begin{remark}\label{rem:infinity}
By the infinity property of Section~\ref{ssec:duality-observer}, the
tangent lines of $X$ passing through $O$ correspond to the points at
infinity of the dual curve, and transverse intersections of a dual branch
with the line at infinity correspond to its asymptotes.
Figure~\ref{fig:smooth-duals}(c) shows this for a circle not surrounding
$O$.
\end{remark}

\subsection{Examples}
\label{sec:examples}

\begin{figure}[htbp]
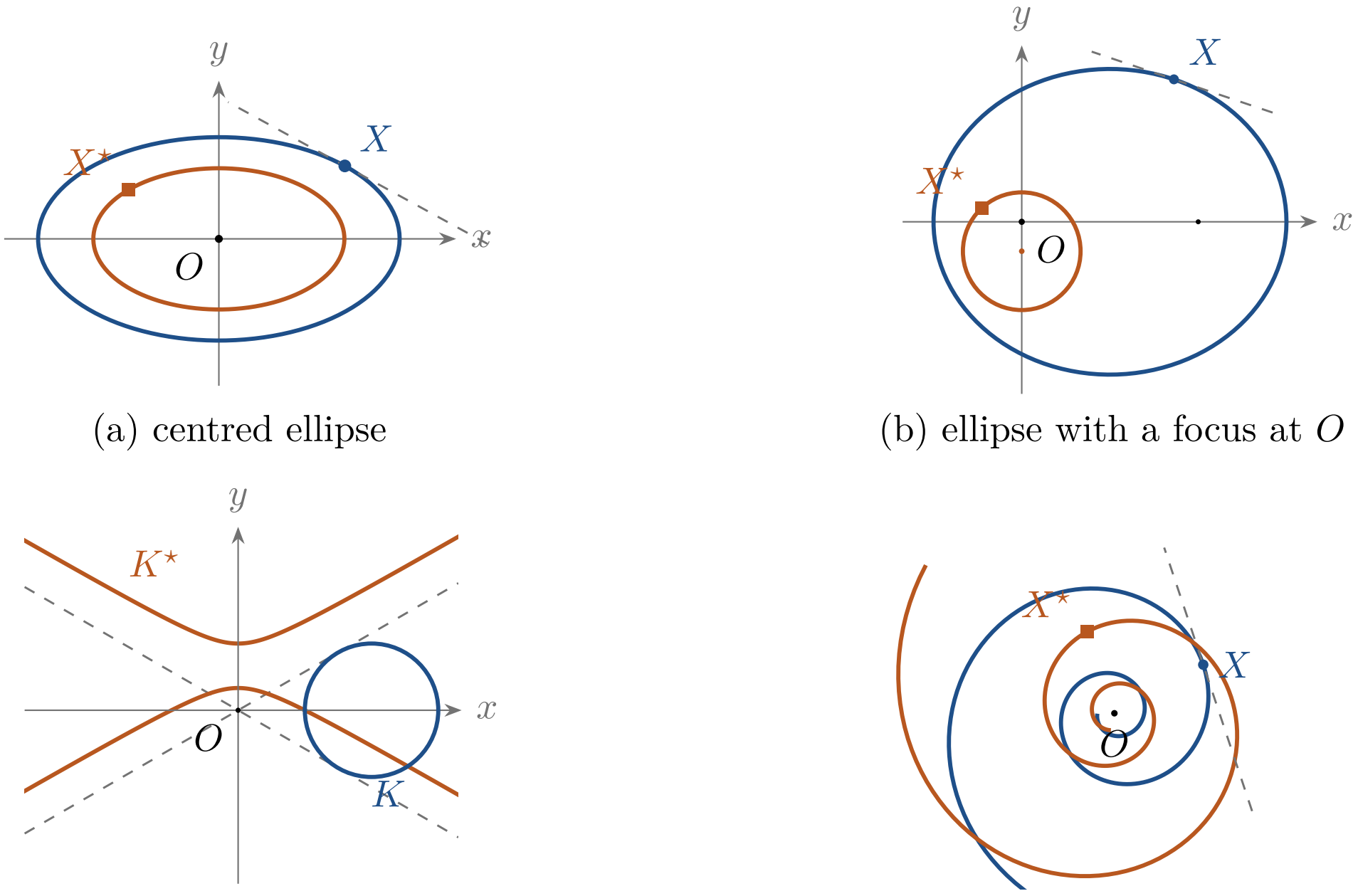

\centering
\begin{minipage}[t]{.48\textwidth}
\centering
\CentredEllipseFigure\\[-1mm]
{\small (a) centred ellipse}
\end{minipage}\hfill
\begin{minipage}[t]{.48\textwidth}
\centering
\FocalEllipseFigure\\[-1mm]
{\small (b) ellipse with a focus at $O$}
\end{minipage}

\vspace{6mm}
\begin{minipage}[t]{.48\textwidth}
\centering
\OutsideCircleFigure\\[-1mm]
{\small (c) observer outside a circle}
\end{minipage}\hfill
\begin{minipage}[t]{.48\textwidth}
\centering
\SpiralFigure\\[-1mm]
{\small (d) logarithmic spiral}
\end{minipage}
\caption{Curves (blue) and their tangent duals (orange): a point $X$, its
tangent line (dashed), and its dual point $X^\star$ are marked.}
\label{fig:smooth-duals}
\end{figure}

\begin{example}[Centred circles and ellipses]\label{ex:centred-ellipse}
For $X(t)=(a\cos t,b\sin t)$ we have
\[
 \lambda=ab,\qquad \theta=-\frac1{ab},\qquad
 X^\star(t)=\Bigl(-\frac{\sin t}{b},\frac{\cos t}{a}\Bigr).
\]
So the dual curve is the centred ellipse $b^2x^2+a^2y^2=1$ (for $a=b=r$
it is the circle of radius $1/r$), and $\theta/\lambda=-1/(a^2b^2)$ is
constant; cf.~\cite[Example~3.8]{Karpenkov2011}.
Figure~\ref{fig:smooth-duals}(a) shows the case $a=1.6$, $b=0.9$.
\end{example}

\begin{example}[Ellipses with a focus at $O$]\label{ex:focal-ellipse}
Let $c=\sqrt{a^2-b^2}$ and $X(t)=(a\cos t+c,b\sin t)$. Then
$|X|=a+c\cos t$ and
\[
 \lambda=b(a+c\cos t),\qquad
 \theta=-\frac{a}{b\,|X|^2},\qquad
 X^\star(t)=\frac{(-a\sin t,\,b\cos t)}{b(a+c\cos t)}.
\]
Hence $\theta/\lambda=-a/(b^2|X|^3)$, and $X^\star$ goes along the circle
with centre $(0,-c/b^2)$ and radius $a/b^2$;
cf.~\cite[Example~3.9]{Karpenkov2011}. This circle is the velocity
hodograph of the Kepler motion (see Section~\ref{sec:kepler}).
Figure~\ref{fig:smooth-duals}(b) shows the case $a=2$, $b=\sqrt3$, i.e.,
the ellipse with foci $O$ and $(2,0)$.
\end{example}

\begin{example}[Logarithmic spirals]\label{ex:spiral}
For $X(t)=ae^{bt}(\cos t,\sin t)$ we have
\[
 \lambda=a^2e^{2bt},\qquad
 \theta=-\frac{(1+b^2)e^{-2bt}}{a^2},\qquad
 X^\star(t)=\frac{\sqrt{1+b^2}}{a}\,e^{-bt}
            \bigl(\cos(t+\psi),\sin(t+\psi)\bigr),
\]
where $\cot\psi=b$. So the dual of a logarithmic spiral is a logarithmic
spiral turning in the opposite direction.
Figure~\ref{fig:smooth-duals}(d) shows the case $a=1$, $b=0.18$.
\end{example}

\begin{remark}
\label{rem:kepler-questions}
In the Euclidean arclength $s$, the curves with constant
$\lambda^2\theta=-\kappa$ are circles, while the curves with constant
$\lambda=\det(X,T)$ are lines and circles centred at $O$, since
$$
\frac{d}{ds}\det(X,T)=\kappa\,X\cdot T.
$$
The ratio $\theta/\lambda$ does
not depend on the parametrisation and is more natural: constant
$\theta/\lambda$ characterises conics centred at $O$, and constant
$|X|^3\theta/\lambda$ characterises conics with a focus at $O$
(Proposition~\ref{prop:hooke} and Theorem~\ref{thm:kepler}).
\end{remark}

\subsection{Duals of conics}

The examples above suggest that duals of conics are conics. This is indeed
the case, and the position of $O$ decides the type of the dual conic.

\begin{proposition}\label{prop:conic-tangent-dual}
Let $K$ be a nondegenerate conic. Then $K^\star$ is a nondegenerate conic,
and the following holds.
\begin{enumerate}
 \item $K^\star$ is an ellipse, a parabola or a hyperbola if $O$ lies on
 zero, one or two real tangent lines of the projective closure of $K$,
 respectively. The parabolic case occurs if and only if $O\in K$.
 \item $K$ is centred at $O$ if and only if $K^\star$ is centred at $O$.
 \item Let $S$ be the circle with centre $C\ne0$ and radius $R$. The dual
 points of the tangent lines of $S$ not passing through $O$ fill the conic
 with focus $O$, directrix $C^\star$, and eccentricity $|C|/R$. Conversely, every conic with focus $O$ and
 eccentricity $e>0$ is the dual of a circle. 
\end{enumerate}
\end{proposition}

\begin{proof}
In projective coordinates the dual of the conic
$C_Q=\{[Z]:Z^{\mathsf T}QZ=0\}$ is
\begin{equation}\label{eq:dual-conic-matrix}
 C_Q^\vee=\{[m]:m^{\mathsf T}Q^{-1}m=0\},
\end{equation}
and the observer duality is this classical duality followed by a fixed
linear map; so it sends nondegenerate conics to nondegenerate conics. Real
points at infinity of $K^\star$ correspond to real tangents of $K$ through
$O$, which gives~(1). Further, $O\in K^\star$ means that the line at
infinity is tangent to $K$. The central symmetry
$X\mapsto-X$ commutes with duality, which gives~(3).

Let us prove~(4). Write $Y=C+u$ with $|u|=R$. The dual point $Z$ of the
tangent line at $Y$ satisfies $\det(Y,Z)=1$ and is parallel to the tangent
direction $Ju$, so $Z=sJu/R$ for some $s$. Using 
$$\det(u,Ju)=R^2 \quad  \hbox{and} \quad 
\det(C,Ju)=u\cdot C,
$$
we find $s=R/(R^2+u\cdot C)$; the denominator
vanishes exactly when the tangent line at $Y$ passes through $O$, which is
the excluded case. Moreover $1-\det(C,Z)=Rs$. Since $|Z|=|s|$, we
get
$$
|Z|=\frac{|C|}{R}\operatorname{dist}(Z,C^\star). 
$$
Conversely, for a
directrix $d$ and an eccentricity $e>0$ take $C$ with $C^\star=d$ and
$R=|C|/e$.
\end{proof}

\section{Kepler's laws and duality}
\label{sec:kepler}

Let us now give a mechanical interpretation of the observer duality.
Following~\cite[Proposition~3.2]{Karpenkov2011}, we define the {\it Kepler
time} $\tau$ by $d\tau=\lambda\,dt$. Then $\det(X,X_\tau)=1$: the radius
vector sweeps area at the constant rate $\frac12$, and the angular
momentum of the motion equals one. It turns out that in this clock the
observer duality is nothing but the passage from positions to velocities.
We start with broken lines and then pass to smooth curves.

\subsection{Broken lines: Newton's polygon}

The discrete frame equations~\eqref{eq:discrete-lls-frame} are exactly
Newton's polygonal construction for Kepler's second
law~\cite[Book~I, Proposition~I]{Newton1687}.

\begin{proposition}\label{prop:discrete-kepler}
Let $\mathbf A$ be a broken line with
$\LLS_O(\mathbf A)=(\lambda_0,\theta_1,\ldots,\lambda_n)$ and dual
$\mathbf A^\star=B_0\ldots B_n$, and suppose that all $\lambda_i>0$. Set
$t_0=0$ and $t_{i+1}=t_i+\lambda_i$, and let a particle move along
$A_iA_{i+1}$ with constant velocity $B_i$ during the time interval
$[t_i,t_{i+1}]$. Then
\begin{enumerate}
 \item the radius vector sweeps area at the constant rate $\frac12$;
 \item at $A_i$ the particle receives the central impulse
 $B_i-B_{i-1}=\theta_iA_i$;
 \item the discrete hodograph $($the broken line of velocities$)$ is
 $\mathbf A^\star$.
\end{enumerate}
Conversely, every piecewise uniform motion along $\mathbf A$ with central
changes of velocity and areal velocity $\frac12$ has edge times
$\lambda_i$ and velocities $B_i$.
\end{proposition}

\begin{proof}
Along the $i$-th edge we have 
$$
\det(A_i+(t-t_i)B_i,B_i)=\det(A_i,B_i)=1,
$$
and~(2) and~(3) follow directly from~\eqref{eq:discrete-lls-frame}.
Conversely, central impulses preserve $\det(A_i,v)$, the areal velocity
$\frac12$ forces 
$$
\det(A_i,v_i)=1, \quad  \hbox{and} \quad  A_{i+1}-A_i=(t_{i+1}-t_i)v_i;
$$
comparing with~\eqref{eq:determinant-dual} we get
$t_{i+1}-t_i=\lambda_i$ and $v_i=B_i$.
\end{proof}

So $\lambda_i$ is the time spent on the $i$-th edge; if some $\lambda_i<0$,
the same formulae hold with the time running backwards on that edge. The
angular element $\theta_i$ is the central impulse per unit radius: it is
attractive for $\theta_i<0$ and repulsive for $\theta_i>0$. For equal steps
$\lambda_i=h$, the equations~\eqref{eq:discrete-lls-frame} form the
St\"ormer--Verlet scheme for $X_{\tau\tau}=fX$ with 
$$
\theta_i=hf(A_i) \quad 
\hbox{and} \det(A_i,B_i)=1
$$
is the exact conservation of angular
momentum~\cite{HairerLubichWanner2006}.

\vspace{2mm}

The simplest discrete orbits are those with constant LLS sequences.

\begin{corollary}[Discrete Hooke law]\label{cor:constant-lls-conic}
Let $\lambda_i=\ell$ and $\theta_i=\eta$ be constant, where $\ell\eta>0$
or $-4<\ell\eta<0$. Then there exists a quadratic form $Q$, invariant
under the linear map $L\in\SL(2,\R)$ with $LA_i=A_{i+1}$ and
$LB_i=B_{i+1}$, such that
\[
 Q(A_i)=1,\qquad Q(B_i)=-\frac{\eta}{\ell}\qquad\hbox{for all } i.
\]
The vertices of $\mathbf A$ lie on a hyperbola centred at $O$ if
$\ell\eta>0$, and on an ellipse centred at $O$ if $-4<\ell\eta<0$. In the
first case the dual vertices lie on the hyperbola $Q=-\eta/\ell$ of the
conjugate family, with the same asymptotes (it is the conjugate hyperbola
$Q=-1$ if and only if $\eta=\ell$); in the second case they lie on the
ellipse $Q=-\eta/\ell>0$.
\end{corollary}

\begin{proof}
By~\eqref{eq:discrete-lls-frame},
$(A_{i+1},B_{i+1})=(A_i+\ell B_i,\,(1+\ell\eta)B_i+\eta A_i)$, so the frame
$(A_i,B_i)$ is moved by a fixed map $L\in\SL(2,\R)$ with trace
$2+\ell\eta$. Eliminating $B_i$ we get
\begin{equation}\label{eq:repeating-lls-recurrence}
 A_{i+1}-(2+\ell\eta)A_i+A_{i-1}=0.
\end{equation}
Since $|{\operatorname{tr}L}|\ne2$, the map $L$ preserves a nondegenerate
quadratic form $Q$, indefinite for $\ell\eta>0$ and definite for
$-4<\ell\eta<0$. As $\lambda_0\ne0$, the vector $A_0$ is not an
eigenvector of $L$, so $Q(A_0)\ne0$, and we rescale $Q$ to get $Q(A_0)=1$.
Denote by $H$ the polar bilinear form of $Q$. Then $Q(A_1)=Q(A_0)$ gives
$H(A_0,B_0)=-\frac12\ell\,Q(B_0)$, hence
$H(B_0,A_1)=H(B_0,A_0)+\ell\,Q(B_0)=\frac12\ell\,Q(B_0)$, and
$Q(B_1)=Q(B_0)$ gives $2\eta H(B_0,A_1)+\eta^2=0$. So
$Q(B_0)=-\eta/\ell$.
\end{proof}

\subsection{Smooth curves: hodographs and central forces}

In Kepler time the frame equations~\eqref{eq:smooth-lls-frame} become
\begin{equation}\label{eq:kepler-frame}
 X_\tau=X^\star,\qquad X^\star_\tau=\frac\theta\lambda\,X,
 \qquad\hbox{and hence}\qquad
 X_{\tau\tau}=\frac\theta\lambda\,X.
\end{equation}
So $X(\tau)$ is a motion in a central field with acceleration
$(\theta/\lambda)X$, and the tangent dual $X^\star=X_\tau$ is its velocity
{\it hodograph}. By Theorem~\ref{thm:continuous-lls-duality}, the curve is
determined up to $\SL(2,\R)$ by the single function $\theta/\lambda$: its
coordinates form a pair of solutions of the Hill equation
$x_{\tau\tau}=(\theta/\lambda)x$ with Wronskian~$1$.

\begin{remark}\label{rem:centro-affine}
The condition $\det(X,X_\tau)=1$ means that $\tau$ is the {\it
centro-affine arclength} of $X$, and $X_{\tau\tau}=kX$ with
$k=\theta/\lambda$ is the centro-affine Frenet equation; up to the sign
convention, $\theta/\lambda$ is the {\it centro-affine curvature} of
$X$~\cite{OvsienkoTabachnikov2005}. In this language the reconstruction
part of Theorem~\ref{thm:continuous-lls-duality} is the fundamental
theorem of centro-affine curve theory, and Proposition~\ref{prop:hooke}
below is the classical description of curves of constant centro-affine
curvature.

Eliminating $B_i$ from~\eqref{eq:discrete-lls-frame} we get the
discrete Hill equation
\begin{equation}\label{eq:Hill}
 \frac{A_{i+1}-A_i}{\lambda_i}-\frac{A_i-A_{i-1}}{\lambda_{i-1}}
 =\theta_iA_i,
\end{equation}
so LLS sequences play the role of a discrete centro-affine curvature.

The duality $X\mapsto X^\star=X_\tau$ is, in its turn, the classical
observation that the hodograph of a central motion is the polar
reciprocal of the orbit turned through a right angle~\cite{Hamilton1847}:
our correlation is precisely the polarity in the unit circle followed by
the rotation~$J$ (Section~\ref{ssec:duality-observer}).
\end{remark}

Let us start with the simplest case of constant $\theta/\lambda$, i.e.,
with a linear central force.

\begin{proposition}[Centred conics]\label{prop:hooke}
Let $X$ be a curve with $\lambda\theta\ne0$. On a connected arc, $\theta/\lambda$ is constant if and only if $X$ lies
on a nondegenerate conic centred at $O$; the conic is an ellipse if
$\theta/\lambda<0$ and a hyperbola if $\theta/\lambda>0$.
\end{proposition}

\begin{proof}
By~\eqref{eq:kepler-frame} we have
\begin{equation}\label{eq:area-parameter-ode}
 \det(X,X_\tau)=1,\qquad
 X_{\tau\tau}=\frac{\theta}{\lambda}X.
\end{equation}
If $\theta/\lambda=c$ is constant, then the solutions are linear images of
$(\cos\sqrt{-c}\,\tau,\sin\sqrt{-c}\,\tau)$ for $c<0$ and of
$(\cosh\sqrt c\,\tau,\sinh\sqrt c\,\tau)$ for $c>0$; the linear map is
invertible, since $\det(X,X_\tau)=1$. Conversely, suppose that
$X^{\mathsf T}HX=1$ for a symmetric matrix $H$, and write
$X_{\tau\tau}=c(\tau)X$. Differentiating twice we get
$X^{\mathsf T}HX_\tau=0$ and $X_\tau^{\mathsf T}HX_\tau=-c(\tau)$, so
\[
 (X,X_\tau)^{\mathsf T}H(X,X_\tau)
 =\begin{pmatrix}1&0\\0&-c(\tau)\end{pmatrix}.
\]
Taking determinants we get $c(\tau)=-\det H$, which is constant.
\end{proof}

Now let us turn to Newton's inverse-square law. Here the dual curve is a
circle.

\begin{theorem}[Kepler's first law via duality]\label{thm:kepler}
Let $X$ be a curve with $\lambda\theta\ne0$. Then on a connected arc the
following conditions are equivalent:
\begin{enumerate}
 \item $X$ is an arc of a conic with a focus at $O$;
 \item the tangent dual $X^\star$ is an arc of a circle;
 \item $|X|^3\theta/\lambda$ is constant.
\end{enumerate}
More precisely, if $|X|^3\theta/\lambda=-\mu$, then $X^\star$ lies on a
circle of radius $|\mu|$ with some center $C$. 
\end{theorem}

\begin{proof}
(3)$\Rightarrow$(2). In polar coordinates $(r,\varphi)$ we have
$\det(X,X_\tau)=r^2\varphi_\tau=1$, so $\varphi$ is a monotone parameter,
and
\[
 \frac{dX^\star}{d\varphi}
 =r^2X^\star_\tau=-\mu\frac{X}{r}=-\mu(\cos\varphi,\sin\varphi).
\]
Integrating, we get $X^\star=C+\mu(-\sin\varphi,\cos\varphi)$ for a
constant vector $C$.

(2)$\Rightarrow$(3). Let $|X^\star-C|=R$. The vector
$X^\star_\tau=(\theta/\lambda)X$ is parallel to $X$ and orthogonal to
$X^\star-C$, so $X^\star-C=\varepsilon RJX/r$ with a constant sign
$\varepsilon$. Differentiating with the help of
$(X/r)_\tau=r^{-2}J(X/r)$ we get $X^\star_\tau=-\varepsilon RX/r^3$, and
hence $|X|^3\theta/\lambda=-\varepsilon R$.

(1)$\Leftrightarrow$(2). If $X^\star$ lies on a circle $S$ with centre
$C$ and radius $R$, then $X=-(X^\star)^\star$ lies on $-(S^\star)$, which
by Proposition~\ref{prop:conic-tangent-dual}(4) is the conic with focus
$O$, directrix $-C^\star=(-C)^\star$, and eccentricity $|C|/R$. The
converse follows from the same proposition, together with
Example~\ref{ex:centred-ellipse} when $X$ is a circle centred at $O$.
\end{proof}

\begin{figure}[htbp]
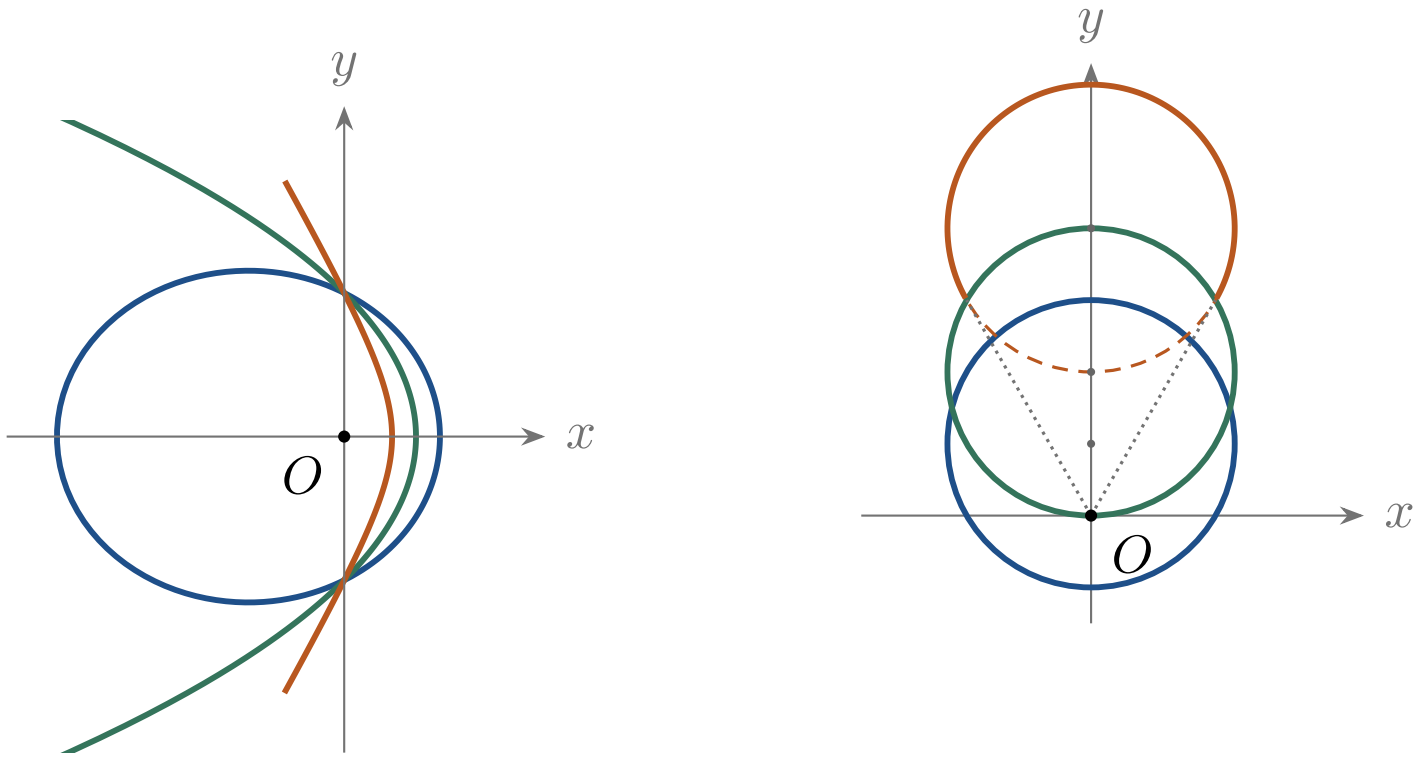

\centering
\KeplerHodographFigure
\caption{Kepler orbits with focus $O$ and their hodographs for
$e=\frac12$ (blue), $e=1$ (green), and $e=2$ (orange); see
Example~\ref{ex:kepler-family}.}
\label{fig:kepler-hodographs}
\end{figure}

\begin{example}[Kepler orbits and their hodograph circles]
\label{ex:kepler-family}
Let $p>0$ and $e\ge0$, and consider the conic with focus $O$ given in polar
coordinates by
\[
 r=\frac{p}{1+e\cos\varphi};
\]
it is an ellipse for $e<1$, a parabola for $e=1$, and a branch of a
hyperbola for $e>1$. Since $r^2\varphi_\tau=1$ in Kepler time, a direct
computation gives
\[
 X^\star=X_\tau=\frac1p\bigl(-\sin\varphi,\;e+\cos\varphi\bigr),
 \qquad
 X_{\tau\tau}=-\frac1p\,\frac{X}{r^3}.
\]
Hence $|X|^3\theta/\lambda=-1/p$, so $\mu=1/p$ is the inverse semi-latus
rectum, and the hodograph is the circle with centre $C=(0,e/p)$ and radius
$1/p$. In accordance with Theorem~\ref{thm:kepler}, the eccentricity is
$|C|/\mu=e$ and the directrix is $(-C)^\star=\{x=p/e\}$. The type of the
orbit is seen from the position of the observer with respect to the
hodograph circle (see Figure~\ref{fig:kepler-hodographs}):
\begin{itemize}
\item for an ellipse, $O$ lies inside the circle, and the whole circle is
traversed;
\item for a parabola, the circle passes through $O$, and the velocity
tends to $0$ at infinity;
\item for a hyperbola, $O$ lies outside the circle, and only the arc
$1+e\cos\varphi>0$ is traversed; its endpoints are the points of tangency
of the two tangent lines from $O$, and these lines are parallel to the
asymptotes of the orbit by Remark~\ref{rem:infinity}.
\end{itemize}
In Figure~\ref{fig:kepler-hodographs} we take $p=1$, so all three
hodographs have radius $1$ and centres $(0,e)$. For the hyperbola only the
solid arc of the circle is traversed, and the dotted lines are the
tangents from $O$. Their length $\sqrt{e^2-1}$ is the speed at infinity.

Moreover, twice the energy is the power of the observer with respect to the
hodograph circle: with $\mu=1/p$,
\[
 \frac12|X_\tau|^2-\frac{\mu}{r}
 =\frac{1+2e\cos\varphi+e^2}{2p^2}-\frac{1+e\cos\varphi}{p^2}
 =\frac{e^2-1}{2p^2}
 =\frac12\bigl(|C|^2-\mu^2\bigr).
\]
For $p=2$ and $e=1$ we get the parabola $y=\frac{x^2}4-1$ after the
clockwise rotation by $\pi/2$. In the parametrisation $X(t)=(2t,t^2-1)$ we
have $\lambda=2(1+t^2)$, $\theta=-(1+t^2)^{-2}$, $|X|=1+t^2$, and
$|X|^3\theta/\lambda=-\frac12$, while $X^\star=(1,t)/(1+t^2)$ goes along
the circle through $O$ with centre $(\frac12,0)$ and radius $\frac12$.
\end{example}

Note that Example~\ref{ex:focal-ellipse} is the case $e=c/a$ and
$p=b^2/a$, with $C=(0,-c/b^2)$ after the rotation by $\pi$. Finally, let
us mention that the Bohlin--Arnold map $z\mapsto z^2$ relates the Hooke
and the Newton cases of Proposition~\ref{prop:hooke} and
Theorem~\ref{thm:kepler}~\cite{Arnold1990}.

\section{Self-dual curves}
\label{sec:selfdual}

In this last section we ask which curves coincide with their duals up to
the symmetries of the construction, i.e., up to $\SL(2,\R)$ and
reparametrisation.

\subsection{Self-duality with respect to an observer}

Throughout this section we assume that $\lambda\theta\ne0$ on an interval
$I$.

\begin{definition}\label{def:selfdual}
A curve $X:I\to\R^2$ is {\it self-dual with respect to $O$} if there exist
$M\in\SL(2,\R)$ and a diffeomorphism $\phi:I\to I$ such that
\begin{equation}\label{eq:lls-selfdual}
 X^\star(t)=M X(\phi(t)).
\end{equation}
\end{definition}

For instance, the unit circle satisfies $X^\star(t)=X(t+\pi/2)$. A centred
ellipse with semi-axes $a$ and $b$ is self-dual only if $ab=1$: its dual
has area $\pi/(ab)$ (see Example~\ref{ex:centred-ellipse}), and
$\SL(2,\R)$ preserves areas.

\begin{proposition}\label{prop:lls-selfdual-criterion}
For a fixed $\phi$, condition~\eqref{eq:lls-selfdual} holds for some
$M\in\SL(2,\R)$ if and only if
\begin{equation}\label{eq:lls-selfdual-criterion}
 -\theta(t)=\phi'(t)\lambda(\phi(t)),\qquad
 -\lambda(t)=\phi'(t)\theta(\phi(t)).
\end{equation}
\end{proposition}

\begin{proof}
The necessity follows from~\eqref{eq:continuous-lls-reparam}
and~\eqref{eq:smooth-lls-exchange}, since $\SL(2,\R)$ preserves the
densities. Conversely, the dual frame $F(t)J$ satisfies the frame
equation~\eqref{eq:smooth-frame-ode} with densities $(-\theta,-\lambda)$,
while $F(\phi(t))$ satisfies it with densities
$(\phi'\lambda\circ\phi,\phi'\theta\circ\phi)$.
Under~\eqref{eq:lls-selfdual-criterion} the two systems coincide, so
$F(t)J=MF(\phi(t))$ with $M=F(t_0)JF(\phi(t_0))^{-1}\in\SL(2,\R)$.
Comparing the first columns we get~\eqref{eq:lls-selfdual}.
\end{proof}

In particular, on a symmetric interval every smooth nowhere vanishing
function $\lambda$ together with $\theta(t)=\lambda(-t)$ gives a self-dual
curve with $\phi(t)=-t$. So self-dual curves form families depending on an
arbitrary function. Let us give an explicit example.

\begin{figure}[htbp]
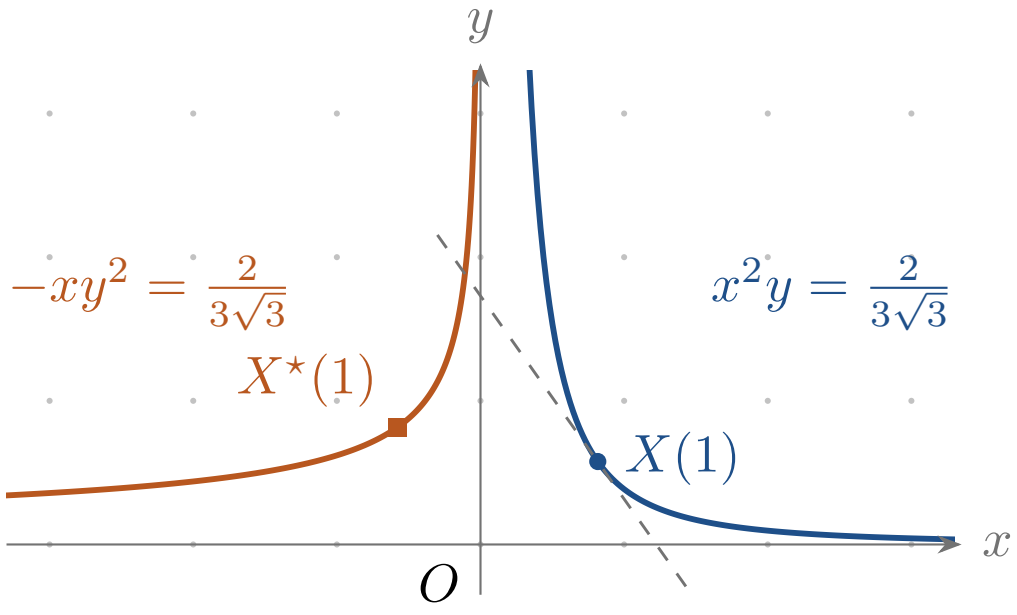

\centering
\SelfDualFigure
\caption{The self-dual cubic $x^2y=2/(3\sqrt3)$ of
Example~\ref{ex:power-selfdual} (blue) and its dual (orange).}
\label{fig:selfdual}
\end{figure}

\begin{example}\label{ex:power-selfdual}
For $p>0$ and $t>0$ set
\begin{equation}\label{eq:power-selfdual}
 X_p(t)=\left(\sqrt{\frac{p}{p+1}}\,t,\;
                  \frac{t^{-p}}{\sqrt{p+1}}\right).
\end{equation}
Let $a=\sqrt{p/(p+1)}$ and $b=1/\sqrt{p+1}$. Then
$X_p(1/t)\cdot X_p(t)=a^2+b^2=1$ and
$X_p(1/t)\cdot X_p'(t)=(a^2-pb^2)/t=0$, so $X_p^\star(t)=JX_p(1/t)$, and
\[
 \lambda_p=-\sqrt p\,t^{-p},\qquad
 \theta_p=-\sqrt p\,t^{p-2},\qquad
 \det(X_p',X_p'')=p\sqrt p\,t^{-p-2}>0.
\]
The curve is given by the equation
\begin{equation}\label{eq:power-selfdual-equation}
 x^p y=\frac{p^{p/2}}{(p+1)^{(p+1)/2}}.
\end{equation}
For every integer $p\ge2$ this is an irreducible curve of degree $p+1$; for
$p=1$ it is the hyperbola $xy=\frac12$, and for $p=2$ it is the cubic
$x^2y=2/(3\sqrt3)$ shown in Figure~\ref{fig:selfdual}. Since
$X_p^\star(t)=JX_p(1/t)$, the dual curve is the rotation of $X_p$ by
$\pi/2$; for instance, the tangent line at $X_p(1)$ has the dual point
$JX_p(1)$. Note that the correspondence $t\mapsto1/t$ reverses the
parametrisation.

Since $\theta_p/\lambda_p=t^{2p-2}$ is constant only for $p=1$,
Proposition~\ref{prop:hooke} shows that for $p\ne1$ these curves are not
conics centred at $O$. In fact, for $p\ne1$ they are not conics at all:
for rational $p=m/k$ in lowest terms, \eqref{eq:power-selfdual-equation}
becomes $x^my^k=\mathrm{const}$, an irreducible curve of degree $m+k\ge3$,
and for irrational $p$ the curve is not algebraic. So self-duality with
respect to the observer does not force a curve to be a conic.
\end{example}

\end{document}